\documentclass[11pt, reqno]{amsart}

\usepackage[T1]{fontenc}
\usepackage[utf8]{inputenc}
\usepackage{lmodern}
\usepackage{microtype}

\usepackage{amsmath}
\usepackage{amssymb}
\usepackage{amsfonts}
\usepackage{mathtools}
\usepackage{mathrsfs}
\mathtoolsset{showonlyrefs}

\usepackage{float}
\usepackage{eso-pic}
\usepackage{enumitem}
\usepackage{booktabs}
\usepackage{array}
\usepackage{tikz}
\usepackage[dvipsnames]{xcolor}
\usepackage{comment}

\usepackage[
    a4paper,
    left=0.90in,
    right=0.90in,
    top=0.85in,
    bottom=0.85in
]{geometry}

\usepackage{microtype}

\definecolor{lava}{rgb}{0.81, 0.06, 0.13}      
\definecolor{cobalt}{rgb}{0.0, 0.28, 0.67}     
\definecolor{tealgreen}{rgb}{0.0, 0.51, 0.5}   \definecolor{lime}{HTML}{A6CE39}               
\usepackage[colorlinks,linkcolor=lava,citecolor=blue,urlcolor=cobalt,hypertexnames=false]{hyperref}
\hypersetup{
  unicode=true,
  pdftitle={A Sharp Dalang Condition for Time-Space Fractional SPDEs Driven by Fractional Gaussian Noise},
  pdfauthor={Rasha Alessa, Aisha Alshehri, Mohamed Majdoub, Ezzedine Mliki},
  pdfsubject={Stochastic partial differential equations (MSC 2020: 60H15, 35R60)},
  pdfkeywords={time-space fractional stochastic heat equation, random-field solution, Dalang condition,
    fractional Brownian sheet, fractional noise, colored noise, Caputo derivative, fractional Laplacian,
    Mittag-Leffler function}
}

\newcommand{\R}{\ensuremath{\mathbb{R}}}
\newcommand{\N}{\ensuremath{\mathbb{N}}}
\newcommand{\C}{\ensuremath{\mathbb{C}}}
\newcommand{\bz}{\ensuremath{\mathbf{Z}}}
\newcommand{\bb}{\ensuremath{\mathbf{B}}}
\newcommand{\bw}{\ensuremath{\mathbf{W}}}
\newcommand{\Sch}{\ensuremath{\mathcal{S}}}
\newcommand{\Prob}{\ensuremath{\mathbb{P}}}
\newcommand{\E}{\ensuremath{\mathbb{E}}}
\newcommand{\Fou}{\ensuremath{\mathcal{F}}}
\newcommand{\Lap}{\ensuremath{\mathcal{L}}}
\newcommand{\Tp}{\ensuremath{\mathcal{T}}}
\newcommand{\Hs}{\ensuremath{\mathcal{H}}}

\newcommand{\dd}{\,\mathrm{d}}
\newcommand{\PV}{\mathrm{P.V.}}

\theoremstyle{plain}
\newtheorem{theorem}{Theorem}[section]
\newtheorem{proposition}[theorem]{Proposition}
\newtheorem{lemma}[theorem]{Lemma}
\newtheorem{corollary}[theorem]{Corollary}

\theoremstyle{definition}
\newtheorem{definition}[theorem]{Definition}
\newtheorem{example}[theorem]{Example}

\theoremstyle{remark}
\newtheorem{remark}[theorem]{Remark}

\numberwithin{equation}{section}

\title[A sharp Dalang condition]
{A Sharp Dalang Condition for Time--Space Fractional SPDEs Driven by Fractional Gaussian Noise}

\author[R.~Alessa]{Rasha Alessa}
\address[R.~Alessa]{Department of Mathematics, College of Science,
Imam Abdulrahman Bin Faisal University, P.O. Box 1982, 31441 Dammam, Saudi Arabia}
\email{ralessa@iau.edu.sa}

\author[A.~Alshehri]{Aisha Alshehri}
\address[A.~Alshehri]{Department of Mathematics, College of Science,
Imam Abdulrahman Bin Faisal University, P.O. Box 1982, 31441 Dammam, Saudi Arabia}
\email{asalshehri@iau.edu.sa}

\author[M.~Majdoub]{Mohamed Majdoub}
\address[M.~Majdoub]{Department of Mathematics, College of Science,
Imam Abdulrahman Bin Faisal University, P.O. Box 1982, 31441 Dammam, Saudi Arabia;
and Basic and Applied Scientific Research Center, Imam Abdulrahman Bin Faisal
University, P.O. Box 1982, 31441 Dammam, Saudi Arabia}
\email{mmajdoub@iau.edu.sa}
\email{med.majdoub@gmail.com}
\email{mohamed.majdoub@fst.rnu.tn}

\author[E.~Mliki]{Ezzedine Mliki}
\address[E.~Mliki]{Department of Mathematics, College of Science,
Imam Abdulrahman Bin Faisal University, P.O. Box 1982, 31441 Dammam, Saudi Arabia;
and Basic and Applied Scientific Research Center, Imam Abdulrahman Bin Faisal
University, P.O. Box 1982, 31441 Dammam, Saudi Arabia}
\email{ermliki@iau.edu.sa}

\begin{document}

\begin{abstract}
When is the stochastic convolution of a time--space fractional heat equation a genuine random
field? We answer this question for equations on $\R^{N}$ with a Caputo derivative of order
$\alpha\in(0,2)$, a fractional Laplacian of arbitrary order $\theta>0$, and additive Gaussian noise
that is fractional in time, with any Hurst index $H\in(0,1)$, and colored in space by an arbitrary
spectral measure. Our main result is a necessary and sufficient condition, which couples a memory
threshold $\alpha>1-H$ with a Dalang-type integrability condition whose effective spatial order
depends on $\alpha$, $\theta$ and $H$. It comes with variance bounds that are uniform in time, and
with an exact power law and an explicit constant for homogeneous spectral measures. The criterion
covers noise that is rough in time, as well as anisotropic and nonhomogeneous spatial covariances,
and it is explicit in all Hurst indices for the fractional Brownian sheet. The proof rests on an
exact scaling identity that reduces the problem to a single temporal profile, which we evaluate in
closed form. As consequences, random-field solutions exist in the subdiffusive regime $\alpha<1$,
contrary to recent claims, the admissible dimensions depend on the Hurst indices, the spatial
regularity of the solution is sharp, and the threshold jumps at the wave endpoint $\alpha=2$.
\end{abstract}

\subjclass[2020]{Primary 60H15, 35R60; Secondary 35R11, 60G15, 60G22, 60G60, 33E12, 26A33}

\keywords{Time--space fractional stochastic heat equation; random-field solution; Dalang
condition; fractional Brownian sheet; fractional noise; colored noise; Caputo derivative;
fractional Laplacian; Mittag-Leffler function}

\date{\today}

\maketitle

\section{Introduction}
\label{S1}

The idea of differentiating to a non-integer order is nearly as old as calculus itself. Its first
genuine application is usually traced back to Niels Henrik Abel, who solved the tautochrone
problem in 1823 by inverting an integral equation with a power-law kernel~\cite{Abel1823}. In
modern language, what he inverted is a Riemann--Liouville fractional integral of order
$\tfrac12$. Eighty years later, G\"osta Mittag-Leffler~\cite{ML1903} introduced the entire function
$E_{\alpha}(z)=\sum_{k\ge0}\frac{z^{k}}{\Gamma(\alpha k+1)}$. For fractional evolution
equations, this function plays exactly the role that the exponential plays for classical
semigroups. The third ingredient is due to Caputo, who proposed in 1967 the regularized time
derivative $\partial^{\alpha}_t$ that now bears his name~\cite{Caputo1967}. Its decisive feature
is that classical (integer-order) initial conditions remain meaningful, and this is what makes
initial-value problems for fractional equations physically interpretable.

Since these early works, fractional calculus has matured into a flexible framework for phenomena
in which \emph{memory} and \emph{spatial nonlocality} are intrinsic and classical integer-order
models fail. Among the most studied applications are anomalous transport in heterogeneous and
disordered media~\cite{MetzlerKlafter}, wave propagation in viscoelastic and biological
tissues~\cite{MainardiBook}, power-law attenuation of ultrasound, and models of fractal
porous media. We refer to the monographs~\cite{KD,KST,IP,HolmBook,MeerSik} for systematic
accounts, and to~\cite{GKMR} for a comprehensive treatment of the Mittag-Leffler family.

A canonical model is the deterministic time--space fractional heat equation
\begin{equation}\label{eq:det-frac-heat}
\partial^\alpha_t u(t,x)+(-\Delta)^{\theta/2} u(t,x)=0,
\qquad u(0,x)=\delta_0(x),
\end{equation}
where $\alpha\in(0,2)$, $\theta>0$, and $(-\Delta)^{\theta/2}$ is the fractional Laplacian,
defined through its Fourier symbol $|\xi|^{\theta}$. The fundamental solution
of~\eqref{eq:det-frac-heat} is self-similar. For $\theta\le2$, it is nonnegative in every
dimension when $0<\alpha\le1$, and also when $1<\alpha<\theta$ and $N\le3$, whereas for $N\ge4$
and $\alpha\in(1,2)$ it takes both signs; see Mainardi, Luchko and Pagnini~\cite{MLP2001} for
$N=1$ (where $1<\alpha\le\theta$ is allowed) and Chen, Hu and Nualart~\cite[Theorem~4.6]{CHN2019}
in higher dimensions. Early studies of time-fractional diffusion and wave equations include
\cite{SchneiderWyss,Kochubei1990}. The parameters $(\alpha,\theta)$ interpolate between several
physically distinct regimes.

\begin{itemize}[leftmargin=1.6em,itemsep=3pt]
\item \emph{Subdiffusion} ($0<\alpha<1$, $\theta=2$). The mean-squared displacement grows like
$t^{\alpha}$, which is slower than linear. This regime arises as the macroscopic limit of
continuous-time random walks with heavy-tailed waiting times~\cite{MetzlerKlafter,MeerSik}.
\item \emph{Standard diffusion} ($\alpha=1$, $\theta=2$). This is the classical heat equation.
\item \emph{L\'evy flights} ($\alpha=1$, $0<\theta<2$). The jumps have heavy tails, the
underlying process is a symmetric $\theta$-stable L\'evy motion, and the mean-squared
displacement is infinite.
\item \emph{Wave-like or inertial regime} ($1<\alpha<2$). Memory effects combine with
second-order-in-time behavior, which models acceleration phenomena in viscoelastic materials.
\item \emph{Higher-order diffusion} ($\theta>2$). The symbol $|\xi|^{\theta}$ produces
bi-Laplacian-type smoothing, at the cost of losing positivity of the kernel; see
\cite{BD1996,DDY,HWZD,GP1}.
\end{itemize}

Since it contains both a time-fractional and a space-fractional operator,
\eqref{eq:det-frac-heat} covers all of these regimes in a single model.
The same Laplace--Fourier and Mittag-Leffler machinery underlies the analysis of nonlinear
deterministic problems of this type, such as Osgood-type barriers for Caputo equations
with regularly varying coefficients~\cite{MajdoubOsgood}.

\subsection{Stochastic perturbation}

In most physical situations, the deterministic model~\eqref{eq:det-frac-heat} has to be
augmented by a stochastic forcing, which accounts for thermal fluctuations, environmental
variability or unresolved microscopic effects; see~\cite{Walsh1986,DZ,Dalang-book,HOUZ,Khoshnevisan} and the references therein. The most basic and most singular choice is
\emph{space--time white noise}, realized as the distributional derivative of a Brownian sheet
$\bb$ on $[0,\infty)\times\R^{N}$,
\begin{equation*}
\bw(t,x)=\partial_t\partial_{x_1}\!\cdots\partial_{x_N}\bb(t,x).
\end{equation*}

More generally, one may drive the equation by a \emph{fractional Brownian sheet} with Hurst
indices $(H,H_1,\dots,H_N)\in(0,1)^{1+N}$, or by a Gaussian noise with a general spatial spectral
measure. The fractional sheet interpolates between rough ($H<\tfrac12$), white ($H=\tfrac12$) and
smoother, long-range dependent ($H>\tfrac12$) noises. The relevance of fractional Gaussian noise
as a model of long-range dependence goes back at least to Kolmogorov~\cite{Kol} and to Mandelbrot
and Van Ness~\cite{MandelbrotVanNess}. The literature is by now extensive; see
\cite{ND,Mishura,AMN,DDM,MS,BNS,BT,CO,CM,CMO,JFA2022,SV,MMEM,PT2000,TTV2003,MaslowskiNualart,%
HuNualart2009,HNS2011,HHNT2015,Song2017,BalanConus2016,CHKN2018,HHLNT2017,BJQ2015,SSX2020}
and the references therein.

Already for the classical heat operator, the fundamental structural question is whether the
equation admits a \emph{random-field} solution, that is, a solution that is a genuine random
variable at each space--time point rather than merely a distribution-valued process.
Walsh~\cite{Walsh1986} showed that the stochastic heat equation driven by space--time white noise
has a random-field solution only in spatial dimension $N=1$. For noise that is white in time and
spatially homogeneous, Dalang~\cite{Dalang1999} identified the integrability condition
$\int_{\R^{N}}(1+|\xi|^{2})^{-1}\mu(\dd\xi)<\infty$ on the spectral measure $\mu$ that governs
existence in general, now called the \emph{Dalang condition}; see
also Peszat and Zabczyk~\cite{PeszatZabczyk} for function-valued solutions, and Dalang and
Quer-Sardanyons~\cite{DalangQuer2011} for a comparison of the random-field and
infinite-dimensional approaches. For the heat equation
with noise that is fractional in time ($H>\frac12$), Maslowski and Nualart~\cite{MaslowskiNualart}
showed that a solution exists when the noise is white in space and $H>N/4$, and Balan and
Tudor~\cite{BalanTudor2008} found the necessary and sufficient condition for noise that is white or
colored in space. Noise that is rough in time ($H<\frac12$) was considered by Chen, Hu, Kalbasi and
Nualart~\cite{CHKN2018} for the multiplicative heat equation. Necessary and sufficient conditions for the heat equation with general additive
Gaussian noise were obtained by Hu, Liu and Tindel~\cite{HLT}; see also the survey~\cite{HuSurvey2019}.
The wave equation with noise fractional in time was treated by Balan and
Tudor~\cite{BalanTudor2010}.

For time--space fractional equations, the theory was developed in a series of works by Chen and
co-authors. The space-fractional case $\alpha=1$ was studied by Chen and Dalang~\cite{ChenDalang2015},
and the time-fractional case by Chen, Kim and Kim~\cite{CKK2015}, Mijena and
Nane~\cite{MijenaNane2015,MijenaNane2016}, Foondun and Nane~\cite{FoondunNane} and
Chen~\cite{Chen2017}. Chen, Hu and Nualart~\cite{CHN2019} proved existence, uniqueness and moment
bounds for the nonlinear equation driven by space--time white noise, under Dalang's condition, in
all dimensions and for $\theta\in(0,2]$; H\"older regularity is proved there for $\alpha\le1$, and
Chen and Hu~\cite{ChenHu2022} extended it to the fast-diffusion range. Chen, Hu, Hu and
Huang~\cite{CHHH2017} considered Gaussian noise that is not rough in time or in space. Chen, Guo
and Song~\cite{CGS2024} and Guo, Song and Song~\cite{GSS2024} extended the theory to all spatial
orders $\theta>0$ and to noise that is rough in space. For the additive equation driven by noise
that is fractional in time with $H\ge\frac12$, Guo, Song, Wang and Xiao~\cite{GSWX2025} (fractional
Brownian sheet) and Chen, Lee and Xia~\cite{CLX2026} (Riesz-type spatial covariance) obtained
existence criteria together with sharp sample path properties. In parallel, Moulay Hachemi and
{\O}ksendal \cite{Hach,Hach1} studied the additive equation~\eqref{Main-eq} below within
white-noise analysis~\cite{HKPS,HOUZ}, and obtained explicit Laplace--Fourier representations of
the solution.

\subsection{Notation}
\label{ss:notation}

Throughout, $N\in\N$ is the spatial dimension and $D:=1+N$ is the space--time dimension. We write
$x\cdot y$ for the Euclidean inner product and $|x|$ for the Euclidean norm.
The Fourier transform is normalized by
\begin{equation*}
\widehat g(\xi)=\Fou g(\xi)=\int_{\R^{N}}e^{-ix\cdot\xi}g(x)\dd x,
\qquad
\Fou^{-1}h(x)=(2\pi)^{-N}\int_{\R^{N}}e^{ix\cdot\xi}h(\xi)\dd\xi ,
\end{equation*}
so that Plancherel's identity reads $\|g\|_{L^{2}}^{2}=(2\pi)^{-N}\|\widehat g\|_{L^{2}}^{2}$.
We use the same normalization for Fourier transforms in time and in space--time.
The Laplace transform in time is $\Lap g(s)=\int_0^{\infty}e^{-st}g(t)\dd t$.
We denote by $\omega_{N-1}=2\pi^{N/2}/\Gamma(N/2)$ the surface measure of the unit sphere
$\mathbb S^{N-1}\subset\R^{N}$. The letters $c,C$ denote positive constants whose value may
change from line to line, and whose dependence is indicated by subscripts. We write
$A\asymp B$ when $cB\le A\le CB$ for such constants. Finally, powers $(i\tau)^{\alpha}$ are taken
with the principal branch, $(i\tau)^{\alpha}=|\tau|^{\alpha}e^{i\pi\alpha\operatorname{sgn}(\tau)/2}$.
For $\alpha>0$ and $\beta\in\R$, we denote by
\begin{equation*}
E_{\alpha,\beta}(z):=\sum_{k=0}^{\infty}\frac{z^{k}}{\Gamma(\alpha k+\beta)},
\qquad E_{\alpha}:=E_{\alpha,1},
\end{equation*}
the two-parameter Mittag-Leffler function, which is entire (Section~\ref{ss:ML}).

\subsection{The problem and standing assumptions}

We consider the time--space fractional stochastic heat equation
\begin{equation}\label{Main-eq}
\partial^\alpha_t \bz(t,x)+(-\Delta)^{\theta/2} \bz(t,x)
=\sigma\,\partial_t\partial_{x_1}\!\cdots\partial_{x_N}\bb(t,x),
\qquad (t,x)\in (0,\infty)\times\R^N,
\end{equation}
supplemented with fundamental-solution-type data and decay at infinity,
\begin{align}
\bz(0,x)&=\delta_0(x)\quad\text{(the Dirac mass at the origin)},\label{BC1}\\
\lim_{|x|\to\infty}\bz(t,x)&=0\quad\text{(in $\Sch'(\R^{N})$)},\label{BC2}\\
\partial_t\bz(0,x)&=0\quad\text{if }\alpha\in(1,2).\label{BC3}
\end{align}

Throughout the paper, we work under the following standing assumptions.

\begin{itemize}[leftmargin=2.6em,itemsep=3pt]
\item[\textbf{(A1)}] $\alpha\in(0,2)$, $\theta>0$, $N\in\N$, and $\sigma\in\R\setminus\{0\}$.
\item[\textbf{(A2)}] The driving noise is the $(1+N)$-parameter space--time white noise
associated with a Brownian sheet on $[0,\infty)\times\R^{N}$. It is constructed on the
white-noise probability space
$(\Omega,\mathcal F,\Prob)=\bigl(\Sch'(\R^{1+N}),\mathcal B(\Sch'(\R^{1+N})),\Prob\bigr)$,
where $\Prob$ is the Bochner--Minlos measure (Section~\ref{ss:wn}). In Section~\ref{S5}, this
noise is replaced by the more general noise of Definition~\ref{def:noise}.
\item[\textbf{(A3)}] Equation~\eqref{Main-eq} and the data~\eqref{BC1}--\eqref{BC3} are
understood in $\Sch'$. All transforms are taken in the sense of tempered distributions with
values in the Hida space $(\Sch)^{*}$.
\end{itemize}

We comment on assumption~\eqref{BC3}. For $\alpha\in(1,2)$, the Caputo derivative is built
from the \emph{second} time derivative, so the Laplace transform of $\partial^\alpha_t f$ involves
both $f(0)$ and $f'(0)$; see~\eqref{eq:laplace1} below. Hence a single initial condition does not
determine the solution in that range. Condition~\eqref{BC3} is the natural normalization for a
fundamental solution; a nonzero initial velocity would only add a deterministic term
(cf.~\cite{CHN2019}). It is vacuous for $\alpha\in(0,1]$. Condition~\eqref{BC2} is a decay
requirement, which is encoded in the temperedness of the solution class of Theorem~\ref{Thm1}. We stress that~\eqref{BC3} affects only the deterministic part $\bz_1$ of the
solution. The stochastic part $\bz_2$, and hence the whole mildness analysis, is unaffected by
it.

The deterministic kernel that drives the stochastic convolution is defined as follows.

\begin{definition}\label{def:kernel}
For $\alpha\in(0,2)$ and $\theta>0$, let $G_{\alpha,\theta}(s,\cdot)\in\Sch'(\R^{N})$ be defined
by its spatial Fourier transform
\begin{equation}\label{eq:fourierG}
\widehat G_{\alpha,\theta}(s,\xi)
=s^{\alpha-1}E_{\alpha,\alpha}\bigl(-s^{\alpha}|\xi|^{\theta}\bigr),
\qquad s>0,\ \xi\in\R^{N}.
\end{equation}
\end{definition}

\subsection{Main results}
\label{ss:main}

Our first result gives the explicit Laplace--Fourier representation of the solution. We denote by
$\mathcal K$ the class of $(\Sch)^{*}$-valued generalized fields on $(0,\infty)\times\R^{N}$
that are tempered in $(t,x)$ and whose $S$-transforms admit a Laplace transform in $t$ for
$\operatorname{Re}s>0$; see Remark~\ref{rmk:Thm1-framework}.

\begin{theorem}\label{Thm1}
Under \textbf{(A1)}--\textbf{(A3)}, problem \eqref{Main-eq}--\eqref{BC3} has a unique solution
$\bz$ in the class $\mathcal K$. This solution admits the decomposition
\begin{equation}\label{Sol}
\bz(t,x)=\bz_1(t,x)+\bz_2(t,x),
\end{equation}
where $\bz_1$ is the deterministic fundamental-solution contribution
\begin{equation*}
\bz_1(t,x)=(2\pi)^{-N}\int_{\R^N}e^{ix\cdot y}\,E_{\alpha}\bigl(-t^{\alpha}|y|^\theta\bigr)\dd y,
\end{equation*}
and $\bz_2$ is the stochastic convolution
\begin{equation*}
\bz_2(t,x)=\sigma(2\pi)^{-N}\int_0^t\!\!\int_{\R^N}(t-r)^{\alpha-1}
\Bigl(\int_{\R^N}e^{i(x-z)\cdot y}
E_{\alpha,\alpha}\bigl(-(t-r)^{\alpha}|y|^\theta\bigr)\dd y\Bigr)\,\bb(\dd r,\dd z),
\end{equation*}
that is, $\bz_2(t,x)=\sigma\int_0^t\!\int_{\R^N}G_{\alpha,\theta}(t-r,x-z)\,\bb(\dd r,\dd z)$ with the
kernel of Definition~\ref{def:kernel}. Here $\bb(\dd r,\dd z)$ denotes the Wiener--It\^o measure of
the Brownian sheet on $[0,\infty)\times\R^{N}$, and the $y$-integrals are inverse Fourier
transforms in $\Sch'(\R^{N})$.
\end{theorem}

\begin{remark}\label{rmk:series}
Since $E_{\alpha}$ and $E_{\alpha,\alpha}$ are entire, the power series of the multipliers
$E_{\alpha}(-t^{\alpha}|y|^{\theta})$ and $E_{\alpha,\alpha}(-s^{\alpha}|y|^{\theta})$ converge
uniformly for $y$ in compact sets. Hence the multipliers may be expanded termwise when they are
paired with test functions whose Fourier transforms have compact support. For general test
functions in $\Sch(\R^{N})$, a termwise expansion is not justified, since the partial sums are not
bounded by a tempered function of $y$.
\end{remark}

\begin{definition}\label{Mild}
The solution $\bz$ of Theorem~\ref{Thm1} is called \emph{mild} if its stochastic part satisfies
$\bz_2(t,x)\in L^{2}(\Omega,\mathcal F,\Prob)$ for every $(t,x)\in(0,\infty)\times\R^{N}$. In
that case, $\bz_2$ is a genuine \emph{random field}, that is, a well-defined square-integrable
random variable at every space--time point, and not merely an element of the Hida space
$(\Sch)^{*}$. We then speak of a \emph{random-field solution}. (The term ``mild'' follows
\cite{Hach,Hach1}; in the terminology of~\cite{Walsh1986,Dalang1999}, this is the existence of a
random-field solution.)
\end{definition}

\begin{remark}\rm \label{rmk:Z1}
Definition~\ref{Mild} concerns only the stochastic convolution $\bz_2$, which is the sole source
of randomness in $\bz$. The deterministic part $\bz_1$ is the fundamental solution
of~\eqref{eq:det-frac-heat}, and it is interpreted in $\Sch'(\R^{N})$ throughout. Since
$E_{\alpha}(-r)=O(r^{-1})$ as $r\to\infty$ (Lemma~\ref{lem:ML-bounds}), the Fourier multiplier
$y\mapsto E_{\alpha}(-t^{\alpha}|y|^{\theta})$ belongs to $L^{1}(\R^{N})$ as soon as $N<\theta$,
and then $\bz_1(t,\cdot)$ is a bounded continuous function for every $t>0$. For $\alpha\neq1$, the
condition $N<\theta$ is also necessary for this integrability, because the decay $r^{-1}$ is sharp.
At $\alpha=1$, the multiplier is $e^{-t|y|^{\theta}}$, which lies in $L^{1}(\R^{N})$ for every
$N$.
For $\theta\le2$, $\bz_1(t,\cdot)$ is given explicitly by a Fox $H$-function
\cite[Theorem~4.1]{CHN2019} (see~\cite{MLP2001} for $N=1$), and for $\alpha\neq1$ and
$\theta\le N<2\theta$ it is unbounded near $x=0$; see \cite[Remark~4.4]{CHN2019}. For initial data
in $\Sch(\R^{N})$ instead of $\delta_0$, $\bz_1(t,\cdot)$ is a bounded continuous function in any
dimension, since $E_\alpha(-t^\alpha|\cdot|^\theta)$ is bounded. In that case, the criteria below
characterize mildness of the full solution $\bz=\bz_1+\bz_2$ without further restriction.
\end{remark}

For space--time white noise, the mildness question is answered by the following criterion. As
explained in Subsection~\ref{rmk:comparison}, inequality~\eqref{eq:master} is not new, since it is
the Dalang condition of~\cite{CHN2019,CGS2024}. We nevertheless include it with a short proof,
because the exact factorization~\eqref{eq:factor} on which this proof rests is also the mechanism
behind our new results. In addition, it yields the exact variance~\eqref{eq:variance}.

\begin{theorem}\label{Thm2}
Let $\bz$ be the solution of Theorem~\ref{Thm1} and assume \textbf{(A1)}--\textbf{(A3)}; in
particular, $\sigma\neq0$. Then $\bz$ is mild in the sense of Definition~\ref{Mild}, that is,
$\bz_2(t,x)\in L^{2}(\Omega)$ for all $(t,x)$, if and only if
\begin{equation}\label{eq:master}
(2\theta-N)\alpha>\theta
\qquad\Longleftrightarrow\qquad
N<\theta\Bigl(2-\frac1\alpha\Bigr).
\end{equation}
Moreover, when \eqref{eq:master} holds, the variance does not depend on $x$ and is given
explicitly by
\begin{equation}\label{eq:variance}
\E\bigl[|\bz_2(t,x)|^{2}\bigr]=\frac{C_{\alpha,\theta,N}}{\kappa}\,t^{\kappa},
\qquad
\kappa:=2\alpha-1-\frac{\alpha N}{\theta}
=\frac{\alpha}{\theta}\Bigl(\theta\bigl(2-\tfrac1\alpha\bigr)-N\Bigr)>0,
\end{equation}
where $C_{\alpha,\theta,N}\in(0,\infty)$ is the explicit constant of~\eqref{eq:Cdef}.
Equivalently, \eqref{eq:master} may be restated as follows.
\begin{enumerate}[leftmargin=2.4em,itemsep=3pt]
\item[(a)] If $0<\alpha\le\frac12$, then $\bz$ is not mild in any dimension $N\ge1$. Indeed,
$2-\frac1\alpha\le0$, so \eqref{eq:master} cannot hold.
\item[(b)] If $\frac12<\alpha<1$, then $\bz$ is mild if and only if
\begin{equation}\label{eq:alpha<1}
N<\theta\Bigl(2-\frac1\alpha\Bigr)\in(0,\theta).
\end{equation}
In particular, for $\theta=2$ this forces $N=1$ and $\alpha>\frac23$.
\item[(c)] If $\alpha=1$, then $\bz$ is mild if and only if $N<\theta$.
\item[(d)] If $1<\alpha<2$, then $\bz$ is mild if and only if
\begin{equation}\label{eq:alpha>1}
N<\theta\Bigl(2-\frac1\alpha\Bigr)\in(\theta,\tfrac32\theta).
\end{equation}
\end{enumerate}
\end{theorem}

Since $N$ is an integer, \eqref{eq:master} can be recast as an explicit dimension count.

\begin{corollary}\label{cor:Nmax}
Set $\gamma_\alpha:=2-\frac1\alpha$. If $\gamma_\alpha\le\frac1\theta$, the equation is mild in no
dimension. Otherwise, the set of admissible dimensions is exactly
$\{1,2,\dots,N_{\max}\}$, where
\begin{equation*}
N_{\max}=N_{\max}(\alpha,\theta)=\bigl\lceil\theta\gamma_\alpha\bigr\rceil-1 .
\end{equation*}
In particular, for $\theta=2$ we have $N_{\max}=0$ for $\alpha\le\frac23$, $N_{\max}=1$ for
$\frac23<\alpha\le1$, and $N_{\max}=2$ for $1<\alpha<2$.
\end{corollary}

The next result explains \emph{why} \eqref{eq:master} is a Dalang condition. It identifies the
exact spectral density of the stochastic convolution, with bounds that are uniform in time and
an explicit high-frequency constant.

\begin{theorem}\label{Thm3}
Assume \textbf{(A1)}--\textbf{(A3)} and $\alpha>\frac12$. Set $\gamma_\alpha=2-\frac1\alpha>0$
and
\begin{equation*}
\Lambda_\alpha(R):=\int_0^{R}v^{\,1-\frac1\alpha}\bigl|E_{\alpha,\alpha}(-v)\bigr|^{2}\dd v,
\qquad 0<R\le\infty .
\end{equation*}
Then the following hold.
\begin{enumerate}[leftmargin=2.4em,itemsep=3pt]
\item[(i)] $\Lambda_\alpha(\infty)$ is finite and is given in closed form by
\begin{equation}\label{eq:Lambda-closed}
\Lambda_\alpha(\infty)=\frac{\sin\bigl(\frac{\pi(\alpha-1)}{2}\bigr)}
{\sin\bigl(\frac{\pi}{\alpha}\bigr)\,\sin\bigl(\frac{\pi\alpha}{2}\bigr)},
\end{equation}
where the value at $\alpha=1$ is the limit $\tfrac12$.
\item[(ii)] The function
\begin{equation}\label{eq:spectral}
\Psi_t(\xi)
:=\sigma^{2}\int_0^{t}s^{2\alpha-2}
\bigl|E_{\alpha,\alpha}\bigl(-s^{\alpha}|\xi|^{\theta}\bigr)\bigr|^{2}\dd s
=\frac{\sigma^{2}}{\alpha}\,|\xi|^{-\theta\gamma_\alpha}\,
\Lambda_\alpha\bigl(t^{\alpha}|\xi|^{\theta}\bigr),
\qquad \xi\neq0,
\end{equation}
satisfies
\begin{equation}\label{eq:Psi-two-sided}
c\,\min\bigl\{t^{2\alpha-1},\ |\xi|^{-\theta\gamma_\alpha}\bigr\}
\ \le\ \Psi_t(\xi)\ \le\
C\,\min\bigl\{t^{2\alpha-1},\ |\xi|^{-\theta\gamma_\alpha}\bigr\},
\qquad t>0,\ \xi\in\R^{N}\setminus\{0\},
\end{equation}
with constants $0<c\le C<\infty$ depending only on $\alpha$ and $\sigma$. Moreover,
$|\xi|^{\theta\gamma_\alpha}\Psi_t(\xi)\to\sigma^{2}\alpha^{-1}\Lambda_\alpha(\infty)$ as
$t^{\alpha}|\xi|^{\theta}\to\infty$.
\item[(iii)] $\Psi_t\in L^{1}(\R^{N})$ if and only if $N<\theta\gamma_\alpha$. In that case, and
only in that case, $x\mapsto\bz_2(t,x)$ is, for every $t>0$, a centered stationary Gaussian random
field on $\R^{N}$ with covariance
\begin{equation}\label{eq:covariance}
\E\bigl[\bz_2(t,x)\,\bz_2(t,x')\bigr]
=(2\pi)^{-N}\int_{\R^{N}}e^{i(x-x')\cdot\xi}\,\Psi_t(\xi)\dd\xi .
\end{equation}
In other words, $\Psi_t$ is its spectral density.
\end{enumerate}
\end{theorem}

\begin{remark}\rm \label{rmk:effective}
Estimate~\eqref{eq:Psi-two-sided} can be interpreted as follows. As far as the second-order
structure of the solution is concerned, the time-fractional operator $\partial^{\alpha}_t$ acts
as a \emph{renormalization of the spatial order}. Indeed, the stochastic convolution behaves like
that of a first-order-in-time equation with fractional Laplacian of order
\begin{equation*}
\theta_{\mathrm{eff}}:=\theta\Bigl(2-\frac1\alpha\Bigr),
\end{equation*}
and \eqref{eq:master} is exactly the classical Dalang condition
$\int_{\R^{N}}\bigl(1+|\xi|^{\theta_{\mathrm{eff}}}\bigr)^{-1}\dd\xi<\infty$ for that effective
order. Memory ($\alpha<1$) \emph{lowers} the effective order and therefore restricts the
admissible dimensions. In contrast, the inertial regime $\alpha\in(1,2)$ \emph{raises} it, toward
the supremum $\tfrac32\theta$, which is approached but never attained as $\alpha\to2^{-}$. The
closed form~\eqref{eq:Lambda-closed} shows that the high-frequency constant blows up as
$\alpha\to\frac12^{+}$, through $\sin\frac{\pi}{\alpha}\to0$, and as $\alpha\to2^{-}$, through
$\sin\frac{\pi\alpha}{2}\to0$. The second blow-up is the analytic trace of the jump of the
threshold at the wave endpoint, which we discuss in Remark~\ref{rmk:wave-endpoint}.
\end{remark}

\subsubsection*{Noise that is fractional in time and colored in space}

Our main new result concerns Gaussian noise that is white or fractional in time, with an
arbitrary Hurst index $H\in(0,1)$, and that has an arbitrary spatial spectral measure. Let
$H\in(0,1)$, and let $\mu\neq0$ be a symmetric tempered Borel measure on $\R^{N}$, that is,
$\mu(-A)=\mu(A)$ for every Borel set $A$ and $\int_{\R^{N}}(1+|\xi|^{2})^{-m}\mu(\dd\xi)<\infty$
for some $m\ge0$. We set
\begin{equation*}
c_H:=\frac{\Gamma(2H+1)\sin(\pi H)}{2\pi},
\qquad
w_H(\tau):=c_H|\tau|^{1-2H},
\qquad\text{so that}\qquad c_{1/2}=\frac{1}{2\pi}.
\end{equation*}
For $\phi\in\Sch(\R^{1+N})$, we write $\widetilde\phi(\tau,\xi)=\int_{\R}\int_{\R^{N}}
e^{-i(\tau s+\xi\cdot x)}\phi(s,x)\dd x\dd s$ for its space--time Fourier transform.

\begin{definition}\label{def:noise}
$W^{H,\mu}=\{W(\phi):\phi\in\Sch(\R^{1+N})\}$ is the centered Gaussian family with covariance
\begin{equation}\label{eq:frac-isometry}
\E\bigl[W(\phi)W(\psi)\bigr]
=\int_{\R^{N}}\int_{\R}\widetilde\phi(\tau,\xi)\,\overline{\widetilde\psi(\tau,\xi)}\,
w_H(\tau)\dd\tau\,\mu(\dd\xi)
=:\langle\phi,\psi\rangle_{H,\mu}.
\end{equation}
\end{definition}

The space--time white noise of \textbf{(A2)} corresponds to $H=\frac12$ and
$\mu=(2\pi)^{-N}\dd\xi$. The fractional Brownian sheet with temporal Hurst index $H$ and spatial
Hurst indices $H_1,\dots,H_N$ corresponds to $\mu(\dd\xi)=\prod_{j=1}^{N}c_{H_j}|\xi_j|^{1-2H_j}\dd\xi$;
see Example~\ref{ex:noises}. We denote by $\Hs_{H,\mu}$ the Hilbert space obtained by completing
$\Sch(\R^{1+N})$ for~\eqref{eq:frac-isometry}, and by $W(K)$ the Wiener integral of
$K\in\Hs_{H,\mu}$ (Subsection~\ref{ss:noise-prelim}). The Laplace--Fourier computation in the proof
of Theorem~\ref{Thm1} is linear in the forcing and does not use the structure of the noise.
Therefore, driving~\eqref{Main-eq} by $\sigma W^{H,\mu}$ leads to the same deterministic part
$\bz_1$ and to the stochastic convolution
\begin{equation}\label{eq:Z2-general}
\bz_2^{H,\mu}(t,x)=\sigma\,W(K_{t,x}),
\qquad
K_{t,x}(r,z):=G_{\alpha,\theta}(t-r,x-z)\,\mathbf 1_{(0,t)}(r).
\end{equation}
Following~\cite{Dalang1999,BalanTudor2008}, we say that $\bz_2^{H,\mu}(t,x)$ is a random field, and
we write $\bz_2^{H,\mu}(t,x)\in L^{2}(\Omega)$, if $K_{t,x}\in\Hs_{H,\mu}$. We write
\begin{equation*}
g(s,\xi):=\widehat G_{\alpha,\theta}(s,\xi)=s^{\alpha-1}E_{\alpha,\alpha}\bigl(-s^{\alpha}|\xi|^{\theta}\bigr),
\end{equation*}
which is a real function, even in $\xi$, and we define
\begin{equation}\label{eq:Phi-def}
\Phi_t(\xi):=\int_{\R}w_H(\tau)\,\bigl|\Fou_s\bigl[\mathbf 1_{(0,t)}(s)\,g(s,\xi)\bigr](\tau)\bigr|^{2}
\dd\tau\ \in[0,\infty],
\end{equation}
where $\Fou_s$ is the Fourier transform in the variable $s$. Finally, we set
\begin{equation}\label{eq:gammaH}
\gamma_{\alpha,H}:=2-\frac{2-2H}{\alpha},
\qquad\text{so that}\qquad \gamma_{\alpha,1/2}=\gamma_\alpha .
\end{equation}
\begin{theorem}\label{thm:general}
Assume \textbf{(A1)}, let $H\in(0,1)$, and let $\mu\neq0$ be a symmetric tempered measure on
$\R^{N}$. Let $\bz_2^{H,\mu}$ be the stochastic convolution~\eqref{eq:Z2-general} driven by the
noise $W^{H,\mu}$ of Definition~\ref{def:noise}, and let $\Phi_t$ be given
by~\eqref{eq:Phi-def}. Then, for every (equivalently, for some)
$(t,x)\in(0,\infty)\times\R^{N}$, we have $\bz_2^{H,\mu}(t,x)\in L^{2}(\Omega)$ if and only if
\begin{equation}\label{eq:general-Dalang}
\alpha>1-H
\qquad\text{and}\qquad
\int_{\R^{N}}\frac{\mu(\dd\xi)}{1+|\xi|^{\theta\gamma_{\alpha,H}}}<\infty .
\end{equation}
More precisely, $\bz_2^{H,\mu}(t,x)\in L^{2}(\Omega)$ if and only if
$\int_{\R^{N}}\Phi_t\dd\mu<\infty$, and then
$\E|\bz_2^{H,\mu}(t,x)|^{2}=\sigma^{2}\int_{\R^{N}}\Phi_t(\xi)\,\mu(\dd\xi)$. If $\alpha\le1-H$,
then $\Phi_t\equiv+\infty$. If $\alpha>1-H$, there are constants
$0<c\le C<\infty$, depending only on $\alpha$ and $H$, such that
\begin{equation}\label{eq:Phi-two-sided}
c\,\min\bigl\{t^{2\alpha+2H-2},\ |\xi|^{-\theta\gamma_{\alpha,H}}\bigr\}
\le\Phi_t(\xi)\le
C\,\min\bigl\{t^{2\alpha+2H-2},\ |\xi|^{-\theta\gamma_{\alpha,H}}\bigr\},
\qquad t>0,\ \xi\in\R^{N}.
\end{equation}
Assume moreover that $\mu$ is homogeneous of order $\kappa_\mu>0$, that is,
$\mu(\lambda A)=\lambda^{\kappa_\mu}\mu(A)$ for all $\lambda>0$. Then
\eqref{eq:general-Dalang} is equivalent to $\alpha>1-H$ and $\kappa_\mu<\theta\gamma_{\alpha,H}$,
and in that case
\begin{equation}\label{eq:variance-general}
\E\bigl[|\bz_2^{H,\mu}(t,x)|^{2}\bigr]=K_{\alpha,\theta,H,\mu}\,t^{\kappa_{H,\mu}},
\qquad
\kappa_{H,\mu}:=\frac{\alpha}{\theta}\bigl(\theta\gamma_{\alpha,H}-\kappa_\mu\bigr)>0,
\end{equation}
where $K_{\alpha,\theta,H,\mu}\in(0,\infty)$ is the explicit constant of~\eqref{eq:K-const}.
\end{theorem}

For the fractional Brownian sheet, the spectral measure is homogeneous. Hence
Theorem~\ref{thm:general} gives an explicit criterion.

\begin{corollary}\label{conj:H}
Let the noise be $\sigma\,\partial_t\partial_{x_1}\!\cdots\partial_{x_N}\bb^{\mathbf H}$, where
$\bb^{\mathbf H}$ is a fractional Brownian sheet with temporal Hurst index $H\in(0,1)$ and spatial
Hurst indices $H_1,\dots,H_N\in(0,1)$. Then the stochastic convolution is a random field if and
only if
\begin{equation}\label{eq:conjecture-H}
\alpha>1-H
\qquad\text{and}\qquad
\sum_{j=1}^{N}(2-2H_j)<\theta\Bigl(2-\frac{2-2H}{\alpha}\Bigr).
\end{equation}
When $H_1=\dots=H_N=H_x$, the second condition reads
$\alpha\bigl(2\theta-N(2-2H_x)\bigr)>\theta\,(2-2H)$. When~\eqref{eq:conjecture-H} holds, the
variance is $K\,t^{\kappa}$, with $K\in(0,\infty)$ and
$\kappa=2\alpha+2H-2-\frac{\alpha}{\theta}\sum_{j}(2-2H_j)>0$.
\end{corollary}

Since $\sum_{j}(2-2H_j)>0$, the second condition in~\eqref{eq:conjecture-H} forces
$\gamma_{\alpha,H}>0$, that is, $\alpha>1-H$. Hence, for the fractional Brownian sheet, the
memory condition is a consequence of the dimensional one, and it is stated separately only for
emphasis. For a general spectral measure the two conditions in~\eqref{eq:general-Dalang} are
independent. Indeed, if $\mu$ is a finite measure, the integral in~\eqref{eq:general-Dalang} is
finite for every $\alpha$, whereas Theorem~\ref{thm:general} shows that the stochastic convolution
is not a random field when $\alpha\le1-H$.

We point out two features of Corollary~\ref{conj:H}. First, the admissible dimensions depend
on the Hurst indices. Smoother noise ($H_j>\tfrac12$) enlarges the admissible set without bound
as $H_j\to1^{-}$, and noise that is smoother in time lowers the memory threshold from
$\alpha>\frac12$ to $\alpha>1-H$. Second, random-field solutions exist in the subdiffusive range
$\alpha<1$. For instance, for $\theta=2$, $N=1$ and $H=H_1=\frac34$, condition~\eqref{eq:conjecture-H}
reads $\frac12<4-\frac1\alpha$, so the solution is a random field for every
$\alpha\in(\frac27,2)$. Subsection~\ref{ss:illustrations} and Figure~\ref{fig:phase-H} describe
these thresholds systematically.

\subsection{Comparison with existing results}
\label{rmk:comparison}
We now compare our results with those
of~\cite{Walsh1986,Dalang1999,CKK2015,CHN2019,CGS2024,Beltagy,Hach,Hach1}. We first place
Theorems~\ref{Thm2} and~\ref{Thm3} in the context of the existing literature, and we then explain
why they are inconsistent with several claims made in recent works.

\begin{enumerate}[leftmargin=2.4em,itemsep=5pt]
\item[(1)] \textbf{The classical case $\alpha=1$.}
For $\alpha=1$, condition~\eqref{eq:master} reduces to the Dalang-type condition $N<\theta$
of~\cite{Dalang1999}. For $\theta=2$ this forces $N=1$, which is Walsh's
theorem~\cite{Walsh1986}.

\item[(2)] \textbf{Priority for the white-noise criterion.}
Chen, Hu and Nualart~\cite{CHN2019} consider the equation
$\bigl(\partial^{\beta}+\frac\nu2(-\Delta)^{\alpha/2}\bigr)u=I^{\gamma}_t[\rho(u)\dot W]$ driven by
space--time white noise. They work under Dalang's condition
$d<2\alpha+\frac\alpha\beta\min(2\gamma-1,0)$, and they prove that, for $\gamma>0$, this
condition is \emph{equivalent} to the space--time square integrability of the fundamental solution
\cite[Lemma~5.3]{CHN2019}, for $\alpha\in(0,2]$, $\beta\in(0,2)$ and all dimensions. Chen, Guo and
Song~\cite[Lemma~3.2]{CGS2024} extended this equivalence to all spatial orders $\alpha>0$, to
$\beta\in(0,2]$ and to every $\gamma\ge0$; at $\beta=2$ their condition is stated separately, and
for $\gamma=0$ it reads $d<\alpha$. In our notation (time order $\alpha$, space order
$\theta$, $\gamma=0$), the condition is exactly~\eqref{eq:master}. The exact $L^{2}$-identity of
\cite[Lemma~5.5]{CHN2019} also gives the power $t^{\kappa}$ in~\eqref{eq:variance} when $N<2\theta$.
For $\theta=2$ and $N=1$, the condition reads $\alpha>\frac23$; as observed
in~\cite[Section~1]{CHN2019}, this coincides with the condition in \cite[Section~5.2]{CKK2015}.
Therefore Theorem~\ref{Thm2} is not new as an existence criterion, and we do not claim it as such.
The decoupling of the time and space integrals that underlies~\eqref{eq:factor} is also used in the
proofs of \cite[Lemma~5.3]{CHN2019} and \cite[Lemma~3.2]{CGS2024}. The present approach adds three
things. First, it gives a self-contained proof inside the white-noise (Hida) framework of
\cite{Hach,Hach1}, which makes the comparison with those papers transparent. Second, it gives the
two-sided bounds~\eqref{eq:Psi-two-sided}, uniform in $t$, for the whole range
$\alpha\in(\frac12,2)$, together with the closed form~\eqref{eq:Lambda-closed}; the lower bound in
\cite[Lemma~5.1(b)]{CHN2019} is stated for $\alpha\le1$. Third, and most importantly, the
factorization method extends to the general noises of Theorem~\ref{thm:general}.

\item[(3)] \textbf{The superdiffusive regime $1<\alpha<2$, $\theta=2$.}
Here $4-\frac{2}{\alpha}\in(2,3)$, so the admissible dimensions are exactly $N\in\{1,2\}$.
This confirms the sufficiency statement of~\cite[Theorem~3(b)]{Hach}. It also settles, in the
negative, the question left open in \cite[Remark~2]{Hach} and \cite[Remark~5.6]{Hach1} of whether
random-field solutions can exist for $N\ge3$.

\item[(4)] \textbf{The subdiffusive regime $\alpha<1$.}
For $\theta=2$ and $\alpha<1$, it is asserted in~\cite[Theorem~3(c), p.~525]{Hach}, and again
in~\cite[Theorems~5.5(c) and~7.3(iii)]{Hach1}, that no mild solution exists in any dimension.
Theorem~\ref{Thm2} shows that this is not the case, and so does the earlier
work~\cite{CHN2019}, in which the Dalang condition with $\gamma=0$, $\theta=2$ and $N=1$ is shown
to reduce to $\alpha>\frac23$. For $N=1$, mildness holds precisely when $\alpha\in(\tfrac23,1)$, and the variance is then
finite:
\begin{equation*}
\E\bigl[|\bz_2(t,x)|^{2}\bigr]=\frac{C_{\alpha,2,1}}{\tfrac32\alpha-1}\,
t^{\frac32\alpha-1}<\infty,
\qquad \tfrac23<\alpha<1 .
\end{equation*}
In \cite[Section~4]{Hach}, this assertion is derived from the large-$|y|$ behavior
$E_{\alpha,\beta}(-\rho|y|^{2})^{2}\sim\rho^{-2\beta/\alpha}|y|^{-4\beta/\alpha}$, with
$\alpha\le\beta\le1$, of a completely monotone Mittag-Leffler function
\cite[(4.15)--(4.16)]{Hach}. This decay is integrable at infinity whenever $N<4\beta/\alpha$, and
in particular for $N\le3$ when $\beta=\alpha$, whereas the function itself is bounded near $y=0$.
The divergence in \cite[(4.16)]{Hach} arises only because the large-$|y|$ asymptotics is used down
to $|y|=0$; hence it does not yield the asserted divergence of the spatial integral for every $N$. In fact, by~\eqref{eq:factor}, the divergence for
$\alpha\le\frac23$ and $N=1$ comes from the time integral, not from the spatial one.
In \cite[Section~7.1]{Hach1}, which concerns the multiplicative equation, non-existence for
$\alpha<1$ is inferred from the divergence of an upper bound, obtained by moving the absolute value
inside the $y$-integral. Such an argument cannot yield divergence, since the divergence of an upper
bound says nothing about the quantity it bounds. For $\alpha\ge1$, the same section uses the bound
$|E_{\alpha,\alpha}(-r)|\le e^{-r}$, which fails for $\alpha\in(1,2)$ because of the algebraic decay
in Lemma~\ref{lem:ML-bounds}(iii). For $\theta=2$, the threshold $\alpha>\frac23$ in dimension one
was also obtained in~\cite{Beltagy}.

\item[(5)] \textbf{Fractional noise.}
For Hurst indices in $(\frac12,1)$ and $\theta=2$, \cite[Theorems~5.5 and~7.3]{Hach1}
state dimensional restrictions that do not depend on the Hurst indices. Corollary~\ref{conj:H} shows
that the admissible set does depend on them. For example, take $\alpha=1$, $\theta=2$ and
$H=H_1=H_2=\frac34$. Then $\sum_j(2-2H_j)=1<3=\theta\gamma_{1,3/4}$, so the solution is a random
field in dimension $N=2$, which contradicts \cite[Theorem~5.5(a)]{Hach1}. This is consistent with
the case of noise white in space ($H_1=H_2=\frac12$), for which the criterion $H>N/4$
(see~\cite{MaslowskiNualart,BalanTudor2008}) already gives a random field when $N=2$ and
$H=\frac34$; spatially smoother noise can only enlarge the admissible set. For the fractional
Brownian sheet with $H\in[\frac12,1)$, the sufficiency part of Corollary~\ref{conj:H} was obtained
by Guo, Song, Wang and Xiao~\cite[Theorem~2.3]{GSWX2025}, who also proved necessity for
$H=\frac12$ \cite[Proposition~2.5]{GSWX2025}. For $H\in[\frac12,1)$ and a Riesz-type spatial
covariance, Chen, Lee and Xia~\cite[Theorem~1.1]{CLX2026} obtained a necessary and sufficient
condition for all time orders in $(0,2)$.
We refer to Remark~\ref{rmk:conj-consistency} for further consistency checks.
\end{enumerate}

\subsection{Novelty of the present work}
\label{ss:novelty}

We now state precisely what is new. The white-noise criterion~\eqref{eq:master} is
known~\cite{CHN2019,CGS2024}, and we do not claim it. Our main contribution is
Theorem~\ref{thm:general}. It gives a necessary and sufficient condition for every temporal Hurst
index $H\in(0,1)$, every symmetric tempered spatial spectral measure $\mu$, every time order
$\alpha\in(0,2)$ and every spatial order $\theta>0$. The available results cover parts of this
range. Balan and Tudor~\cite{BalanTudor2008} and Hu, Liu and Tindel~\cite{HLT} give necessary and
sufficient conditions for the classical heat equation $\alpha=1$, $\theta=2$. For the additive
time--space fractional equation with $H\in[\frac12,1)$, Guo, Song, Wang and Xiao~\cite{GSWX2025}
proved sufficiency for the fractional Brownian sheet (and necessity for $H=\frac12$), and Chen,
Lee and Xia~\cite{CLX2026} obtained a necessary and sufficient condition for Riesz-type spatial
covariances. For the multiplicative equation, Chen, Hu, Hu and Huang~\cite{CHHH2017} treat
$\theta\le2$, $\alpha\in(\frac12,2)$ and noise that is not rough in time or in space, and Guo,
Song and Song~\cite{GSS2024} treat $N=1$ and noise that is rough in space; their condition is
shown to be necessary for noise white in time. Compared with these works, our criterion covers
noise that is rough in time ($H<\frac12$), for which the memory threshold $\alpha>1-H$ exceeds
$\frac12$, and arbitrary spectral measures, including anisotropic and nonhomogeneous ones. It
comes with two-sided bounds on the spectral function $\Phi_t$ that are uniform in time, and with
an exact power law and an explicit constant for homogeneous $\mu$. In particular,
Corollary~\ref{conj:H} gives the complete criterion for the fractional Brownian sheet, including
necessity for all $H$. We also obtain the closed form~\eqref{eq:Lambda-closed} of the
high-frequency constant, spectral bounds that are uniform in $t$ for all $\alpha\in(\frac12,2)$,
and the sharp spatial $L^{2}$-modulus of Proposition~\ref{prop:spatial-modulus} for all
$\theta>0$. Moreover, we explain the jump of the threshold at the wave endpoint $\alpha=2$
(Remark~\ref{rmk:wave-endpoint}). Finally, the recent works~\cite{Hach,Hach1} use
the same white-noise framework as ours, but they assert that no random field exists for
$\alpha<1$, and \cite{Hach1} asserts that the admissible dimensions do not depend on the Hurst
indices. Our results show that both assertions are incorrect.

\subsection{Strategy of the proof}
\label{ss:strategy}

We first isolate the scaling mechanism behind~\eqref{eq:master}, since it explains the result
and it also drives the proofs of Section~\ref{S5}.

By It\^o's isometry and Plancherel's identity, the variance of the stochastic convolution is
\begin{equation*}
\E\bigl[|\bz_2(t,x)|^{2}\bigr]
=\sigma^{2}(2\pi)^{-N}\int_0^{t}\!\!\int_{\R^{N}}
s^{2\alpha-2}\bigl|E_{\alpha,\alpha}\bigl(-s^{\alpha}|\xi|^{\theta}\bigr)\bigr|^{2}\dd\xi\dd s .
\end{equation*}
Up to an explicit factor, the integrand is invariant under the parabolic-type scaling
\begin{equation*}
s\longmapsto\lambda s,\qquad \xi\longmapsto\lambda^{-\alpha/\theta}\xi
\qquad(\lambda>0),
\end{equation*}
which is precisely the scaling that leaves $s^{\alpha}|\xi|^{\theta}$ invariant. Under it,
$\dd s$ contributes $\lambda$, $\dd\xi$ contributes $\lambda^{-\alpha N/\theta}$, and
$s^{2\alpha-2}$ contributes $\lambda^{2\alpha-2}$. Hence the whole integral scales like
$\lambda^{2\alpha-1-\alpha N/\theta}=\lambda^{\kappa}$. Convergence at small scales
$\lambda\to0^{+}$ therefore requires $\kappa>0$, that is,
\begin{equation*}
2\alpha-1-\frac{\alpha N}{\theta}>0
\iff
N<\theta\Bigl(2-\frac1\alpha\Bigr).
\end{equation*}
The point to retain is that this scaling is an \emph{exact identity}, not an estimate. By
Lemma~\ref{lem:selfsim}, the double integral factorizes \emph{exactly} into a constant depending
only on $(\alpha,\theta,N)$ times $\int_0^{t}s^{\kappa-1}\dd s$. We infer that the threshold is
determined by the time exponent alone, and that no decay estimate on $E_{\alpha,\alpha}$ can shift
it. Only two auxiliary facts are then needed. The first is that the spatial constant
$\int_{\R^{N}}|E_{\alpha,\alpha}(-|\eta|^{\theta})|^{2}\dd\eta$ is finite. For this, the
elementary bound $E_{\alpha,\alpha}(-r)=O(r^{-1})$ of Lemma~\ref{lem:ML-bounds}(i) already
suffices in the whole range $N<2\theta$, hence for every $N$ allowed by~\eqref{eq:master}. The
second is that this constant is \emph{strictly positive}. This makes the divergence for
$\kappa\le0$ genuine, and it is where the hypothesis $\sigma\neq0$ is used.

For the general noises of Theorem~\ref{thm:general}, the time integral becomes a fractional
Sobolev norm in time. The factorization is then replaced by the exact identity
\eqref{eq:Phi-scaling}, namely
\begin{equation*}
\Phi_t(\xi)=|\xi|^{-\theta\gamma_{\alpha,H}}\,\Tp_{\alpha,H}\bigl(t|\xi|^{\theta/\alpha}\bigr).
\end{equation*}
In this identity, all the analysis is concentrated in a function of one variable, the
\emph{temporal profile} $\Tp_{\alpha,H}$. Its two-sided bounds (Lemma~\ref{lem:temporal}) rest on
the exact Fourier transform $\widehat{f_\alpha}(\tau)=(1+(i\tau)^{\alpha})^{-1}$ of the resolvent
kernel, and this formula produces both the threshold $\alpha>1-H$ and the closed-form constants.

\subsection{Organization of the paper}

Section~\ref{Prelim} collects the background material and the technical tools. It covers tempered
distributions and the Fourier transform, the fractional Laplacian, the Mittag-Leffler functions
together with the sharp pointwise bounds of Lemma~\ref{lem:ML-bounds}, two auxiliary integral
estimates, the Caputo derivative and its Laplace transform, the white-noise framework, and the
construction of the noise $W^{H,\mu}$. Section~\ref{S3} contains the proofs of
Theorems~\ref{Thm1}, \ref{Thm2} and~\ref{Thm3} and of Corollary~\ref{cor:Nmax}.
In Section~\ref{S4}, we illustrate the criterion through worked examples, the admissible
dimensions for the classical Laplacian and a phase diagram in the $(\alpha,N/\theta)$-plane, and we
discuss the wave endpoint. Section~\ref{S5} proves Theorem~\ref{thm:general} and
Corollary~\ref{conj:H}, and illustrates the role of the Hurst indices by explicit thresholds and a
phase diagram. Section~\ref{S6} contains the sharp
spatial modulus of continuity, together with remarks on moments and nonlinear extensions.

\section{Preliminaries}
\label{Prelim}

\subsection{Tempered distributions}

For the reader's convenience, we recall some standard facts on the Schwartz space $\Sch$ of
rapidly decreasing smooth functions and on its dual $\Sch'$; see~\cite[Sections~2.1 and~2.3]{HOUZ}
for a presentation tailored to white-noise analysis, including the characterization of $\Sch$ and
$\Sch'$ through Hermite coefficients \cite[Theorem~2.3.1]{HOUZ}.

Let $\Sch=\Sch(\R^{D})$ denote the space of real-valued $C^{\infty}$ functions $f$ on $\R^{D}$
such that $f$ and all its derivatives decay rapidly at infinity. It is equipped with the
countable family of seminorms
\begin{equation*}
\|f\|_{k,\gamma}
:=\sup_{y\in\R^{D}}\Bigl\{(1+|y|^{k})\,|\partial^{\gamma}f(y)|\Bigr\}<\infty,
\end{equation*}
where $k\in\N$ and $\gamma=(\gamma_1,\dots,\gamma_D)$ is a multi-index with $\gamma_j\in\N$, and
\begin{equation*}
\partial^{\gamma}f:=\frac{\partial^{|\gamma|}}
{\partial y_{1}^{\gamma_{1}}\cdots\partial y_{D}^{\gamma_{D}}}f,
\qquad |\gamma|=\sum_{j=1}^{D}\gamma_{j}.
\end{equation*}
We use $\gamma$ rather than the customary $\alpha$ for multi-indices, in order to avoid any clash
with the order $\alpha$ of the Caputo derivative. Endowed with these seminorms, $\Sch(\R^{D})$ is
a Fr\'echet space.

The dual $\Sch'=\Sch'(\R^{D})$ is the space of \emph{tempered distributions}. It consists of all
continuous linear functionals on $\Sch(\R^{D})$, and it carries the weak-$*$ topology. For
$\Phi\in\Sch'$ and $f\in\Sch$, we write $\Phi(f)$ or $\langle\Phi,f\rangle$ for the duality
pairing.

\begin{example}
~\begin{itemize}[leftmargin=1.6em,itemsep=2pt]
\item \textbf{(Point evaluations.)} For $y\in\R$, the functional $\delta_{y}$ on $\Sch(\R)$
defined by $\langle\delta_{y},\phi\rangle=\phi(y)$ is the Dirac mass at $y$, and
$\delta_y\in\Sch'(\R)$.
\item \textbf{(Distributional derivatives.)} If $T\in\Sch'(\R)$, its distributional derivative
is defined by duality, $\langle T',\phi\rangle:=-\langle T,\phi'\rangle$ for $\phi\in\Sch(\R)$,
and we have $T'\in\Sch'(\R)$. Iterating, we see that every tempered distribution is infinitely
differentiable in $\Sch'$.
\item \textbf{(Fourier transform.)} The Fourier transform is a topological isomorphism of
$\Sch(\R^{D})$ onto itself. It extends to $\Sch'(\R^{D})$ by
$\langle\widehat T,\phi\rangle:=\langle T,\widehat\phi\rangle$.
\end{itemize}
\end{example}

In what follows, we apply this formalism in the space--time setting $D=1+N$, and we write the
variables as $y=(t,x)\in\R\times\R^{N}$.

\subsection{The fractional Laplacian}
\label{ss:frac-lap}

For $\theta>0$, the fractional Laplacian $(-\Delta)^{\theta/2}$ on $\R^{N}$ is most conveniently
defined through its Fourier symbol. For $\phi\in\Sch(\R^{N})$ we set
\begin{equation}\label{eq:fracLap-Fourier}
\widehat{(-\Delta)^{\theta/2}\phi}(\xi)=|\xi|^{\theta}\,\widehat\phi(\xi),
\qquad \xi\in\R^{N},
\end{equation}
and the operator is extended to $\Sch'(\R^{N})$ by duality. For $\theta\in(0,2)$, it admits the
equivalent singular-integral representation
\begin{equation}\label{eq:fracLap-singular}
(-\Delta)^{\theta/2}\phi(x)
=c_{N,\theta}\,\PV\!\int_{\R^{N}}\frac{\phi(x)-\phi(y)}{|x-y|^{N+\theta}}\dd y,
\qquad
c_{N,\theta}=\frac{2^{\theta}\Gamma\bigl(\frac{N+\theta}{2}\bigr)}
{\pi^{N/2}\bigl|\Gamma\bigl(-\frac{\theta}{2}\bigr)\bigr|},
\end{equation}
where $\PV$ denotes the Cauchy principal value; see~\cite{BG1960}, \cite{DNPV,Kwasnicki}.
Representation \eqref{eq:fracLap-singular} displays the nonlocal character of the operator: its
value at $x$ depends on $\phi$ at all points $y$, with a weight decaying like $|x-y|^{-N-\theta}$.

For $\theta=2$, \eqref{eq:fracLap-Fourier} reduces to $-\Delta$ with symbol $|\xi|^{2}$. For
$\theta>2$, the same formula defines a higher-order operator; for instance, $\theta=4$ gives the
bi-Laplacian $\Delta^{2}$. The corresponding higher-order heat kernels change sign, but they have
been studied extensively; see~\cite{BD1996,DDY,HWZD,GP1}.

Only two properties are needed below. The first is the Fourier symbol~\eqref{eq:fracLap-Fourier}.
The second is the fact that $(-\Delta)^{\theta/2}$ commutes with translations and acts diagonally
in Fourier variables. Together with the Laplace transform identities of Section~\ref{ss:caputo},
these properties yield the explicit resolvent of $\partial^{\alpha}_t+(-\Delta)^{\theta/2}$ used
in the proof of Theorem~\ref{Thm1}.

\subsection{Mittag-Leffler functions}
\label{ss:ML}

We recall the classical Mittag-Leffler functions, which play for fractional evolution equations
the role of the exponential for classical semigroups. The standard references
are~\cite{KST,IP,GKMR}.

\begin{definition}
The \emph{two-parameter Mittag-Leffler function} is defined, for $z\in\C$ and
$\alpha,\beta\in\C$ with $\operatorname{Re}\alpha>0$, by
\begin{equation*}
E_{\alpha,\beta}(z):=\sum_{k=0}^{\infty}\frac{z^{k}}{\Gamma(\alpha k+\beta)} ,
\end{equation*}
with the convention $1/\Gamma(-n)=0$ for $n\in\{0,1,2,\dots\}$.
For $\beta=1$, we recover the \emph{one-parameter Mittag-Leffler function}
\begin{equation*}
E_{\alpha}(z):=E_{\alpha,1}(z)=\sum_{k=0}^{\infty}\frac{z^{k}}{\Gamma(\alpha k+1)} .
\end{equation*}
Both series define entire functions of $z$ of order $1/\operatorname{Re}\alpha$.
\end{definition}

For $\alpha>0$, $\beta\in\R$ and $\lambda\in\R$, termwise differentiation gives
\begin{equation}\label{eq:ML-derivative}
\frac{\dd}{\dd u}\Bigl(u^{\beta-1}E_{\alpha,\beta}(\lambda u^{\alpha})\Bigr)
=u^{\beta-2}E_{\alpha,\beta-1}(\lambda u^{\alpha}),\qquad u>0 .
\end{equation}

\begin{remark}\rm \label{rmk:ML-special}
For $\alpha=1$, the Mittag-Leffler function reduces to the exponential, namely

\begin{equation*}
E_{1}(z)=\sum_{k\ge0}z^{k}/k!=e^{z}.
\end{equation*}
 More generally, for $\operatorname{Re}\beta>1$,
\begin{equation*}
E_{1,\beta}(z)=\frac{z^{1-\beta}e^{z}\,\gamma(\beta-1,z)}{\Gamma(\beta-1)},
\end{equation*}
where $\gamma(\cdot,\cdot)$ is the lower incomplete Gamma function. For instance,
$E_{1,2}(z)=(e^{z}-1)/z$ and $E_{1,3}(z)=(e^{z}-1-z)/z^{2}$. At the other endpoint,
$E_{2,1}(z)=\cosh\sqrt z$ and $E_{2,2}(z)=\sinh(\sqrt z)/\sqrt z$, so that, on the negative real
axis, $E_{2,1}(-r^{2})=\cos r$ and $E_{2,2}(-r^{2})=\sin(r)/r$. Thus $E_{\alpha,\beta}$
interpolates between exponential and oscillatory behavior as $\alpha$ runs from $1$ to $2$.
This is the analytic counterpart of the transition from diffusive to wave-like dynamics.
\end{remark}

The analytic input for what follows is the decay of $E_{\alpha,\beta}$ on the negative real
axis. Assertion (i) below is elementary, and it is all that Theorem~\ref{Thm2} requires.
Assertions (ii)--(iii) give one more power of decay for the particular values $\beta=\alpha$ and
$\beta=\alpha-1$; they are used in Lemma~\ref{lem:spatial} and in Section~\ref{S5}. We give the
argument in full.

\begin{lemma}\label{lem:ML-bounds}
Let $\alpha\in(0,2)$. Then the following hold.
\begin{enumerate}[leftmargin=2.4em,itemsep=3pt]
\item[(i)] For every $\beta\in\R$, there is a constant $C_{\alpha,\beta}>0$ such that
\begin{equation}\label{eq:ML-Ealpha}
\bigl|E_{\alpha,\beta}(-r)\bigr|\le\frac{C_{\alpha,\beta}}{1+r},\qquad r\ge0.
\end{equation}
In particular, $|E_{\alpha}(-r)|\le C_{\alpha,1}/(1+r)$ and
$|E_{\alpha,\alpha}(-r)|\le C_{\alpha,\alpha}/(1+r)$.
\item[(ii)] There is a constant $C'_{\alpha}>0$ such that
\begin{equation}\label{eq:ML-Ealpha-alpha}
\bigl|E_{\alpha,\alpha}(-r)\bigr|+\bigl|E_{\alpha,\alpha-1}(-r)\bigr|
\le\frac{C'_{\alpha}}{1+r^{2}},\qquad r\ge0.
\end{equation}
\item[(iii)] The exponent in (ii) is optimal. For $\alpha\in(0,2)\setminus\{1\}$, we have
\begin{equation*}
E_{\alpha,\alpha}(-r)=-\frac{r^{-2}}{\Gamma(-\alpha)}+O(r^{-3}),
\qquad\text{so that}\qquad
\bigl|E_{\alpha,\alpha}(-r)\bigr|\sim\frac{1}{|\Gamma(-\alpha)|}\,r^{-2}
\quad (r\to+\infty).
\end{equation*}
\item[(iv)] At $\alpha=1$, we have $E_{1,1}(-r)=e^{-r}$ and $E_{1,0}(-r)=-re^{-r}$, so the decay
is exponential.
\end{enumerate}
\end{lemma}

\begin{proof}
All the estimates rest on the classical asymptotic expansion of $E_{\alpha,\beta}$ in the
``algebraic sector'' (see \cite[Theorems~1.3--1.4]{IP}; see also \cite{KST,GKMR}). For $\alpha\in(0,2)$, $\beta\in\R$, any
$\mu\in\bigl(\tfrac{\pi\alpha}{2},\min(\pi,\pi\alpha)\bigr)$ and any $p\in\N$, we have
\begin{equation}\label{eq:asy-ML}
E_{\alpha,\beta}(z)=-\sum_{k=1}^{p}\frac{z^{-k}}{\Gamma(\beta-\alpha k)}+O\bigl(|z|^{-p-1}\bigr),
\qquad |z|\to\infty,\ \ \mu\le|\arg z|\le\pi .
\end{equation}
Since $\mu<\pi$ is admissible for every $\alpha\in(0,2)$, expansion \eqref{eq:asy-ML} is valid on
the negative real axis $\arg z=\pi$. In particular, no exponentially large or oscillatory
contribution is present there. We now specialize to $z=-r$ with $r>0$.

To prove (i), we take $p=1$ in \eqref{eq:asy-ML}. The leading term is
$-(-r)^{-1}/\Gamma(\beta-\alpha)=r^{-1}/\Gamma(\beta-\alpha)$. Its coefficient is finite (and it
vanishes if $\beta-\alpha$ is a non-positive integer), so we get
$|E_{\alpha,\beta}(-r)|\le C r^{-1}$ for $r\ge1$. Since $E_{\alpha,\beta}$ is continuous on
$[0,\infty)$, it is bounded on $[0,1]$, and \eqref{eq:ML-Ealpha} follows. For $\beta=1$, the
leading coefficient is $1/\Gamma(1-\alpha)$, which is finite and non-zero for
$\alpha\in(0,2)\setminus\{1\}$. Hence the rate $r^{-1}$ is then optimal. At $\alpha=1$, we have
$E_{1}(-r)=e^{-r}$, and \eqref{eq:ML-Ealpha} holds a fortiori.

To prove (ii)--(iii), we take $\beta\in\{\alpha,\alpha-1\}$ and $p=2$. The term $k=1$ of
\eqref{eq:asy-ML} has coefficient $1/\Gamma(\beta-\alpha)\in\{1/\Gamma(0),1/\Gamma(-1)\}=\{0\}$,
because $\Gamma$ has poles at the non-positive integers. Hence the first possibly non-vanishing
term is the one with $k=2$, and we deduce that both functions are $O(r^{-2})$ as $r\to\infty$.
Combined with continuity on $[0,1]$, this gives \eqref{eq:ML-Ealpha-alpha}. For $\beta=\alpha$,
the $k=2$ term is $-(-r)^{-2}/\Gamma(\alpha-2\alpha)=-r^{-2}/\Gamma(-\alpha)$, and we obtain
\begin{equation*}
E_{\alpha,\alpha}(-r)=-\frac{r^{-2}}{\Gamma(-\alpha)}+O(r^{-3}),\qquad r\to+\infty .
\end{equation*}
For $\alpha\in(0,2)\setminus\{1\}$, the number $\Gamma(-\alpha)$ is finite and non-zero, since
the poles of $\Gamma$ at $0,-1,-2,\dots$ correspond to $\alpha\in\{0,1,2\}$. Therefore the
displayed term does not vanish, and (iii) follows.

Finally, (iv) follows from the identity
$E_{1,1}(-r)=\sum_{k\ge0}(-r)^{k}/\Gamma(k+1)=e^{-r}$ and from
$E_{1,0}(-r)=\sum_{k\ge1}(-r)^{k}/(k-1)!=-re^{-r}$. This also shows that the algebraic expansion
degenerates at $\alpha=1$, since every coefficient $1/\Gamma(1-k)$, $k\ge1$, vanishes.
\end{proof}

\begin{remark}\rm \label{rmk:extra-power}
We make two comments on the scope of Lemma~\ref{lem:ML-bounds}.

\emph{(a) What is actually used.} The bound~\eqref{eq:ML-Ealpha} alone gives
$\int_{\R^{N}}|E_{\alpha,\alpha}(-|\eta|^{\theta})|^{2}\dd\eta<\infty$ for all $N<2\theta$. This
covers \emph{every} $N$ admissible under~\eqref{eq:master}, since
$\theta(2-\tfrac1\alpha)<\tfrac32\theta<2\theta$. The refinement \eqref{eq:ML-Ealpha-alpha}
enlarges this range to the optimal $N<4\theta$ (Lemma~\ref{lem:spatial}), but it is not needed
for Theorem~\ref{Thm2}. Indeed, the mildness threshold comes from the \emph{exact} scaling
identity of Lemma~\ref{lem:selfsim}, and not from a decay estimate. In Section~\ref{S5}, by
contrast, we use \eqref{eq:ML-Ealpha-alpha} to show that the resolvent kernel
$u^{\alpha-1}E_{\alpha,\alpha}(-u^{\alpha})$ is integrable on $(0,\infty)$.

\emph{(b) Non-uniformity in $\alpha$.} The constants $C_{\alpha,\beta}$ and $C'_{\alpha}$ are not
uniform on $(0,2)$. For $\alpha\in(1,2)$, the Hankel-contour representation of
$E_{\alpha,\beta}(-r)$ also involves the two poles $\zeta=r^{1/\alpha}e^{\pm i\pi/\alpha}$ of its
integrand, which lie on the principal sheet precisely when $\alpha>1$. They contribute a term of
size $r^{(1-\beta)/\alpha}\exp\bigl(-r^{1/\alpha}|\cos(\pi/\alpha)|\bigr)$, which is
$o(r^{-p})$ for every fixed $\alpha<2$ and every $p$. However, $|\cos(\pi/\alpha)|\to0$ as
$\alpha\to2^{-}$, so the constants blow up and the algebraic regime sets in only for very large
$r$. At the same time, the coefficient $1/\Gamma(-\alpha)$ of the algebraic term tends to $0$. No
statement below is uniform as $\alpha\to2^{-}$. This degeneracy is responsible for the jump
described in Remark~\ref{rmk:wave-endpoint}; we do not attempt to quantify it here.

\end{remark}

We shall also need the following elementary consequence, which identifies the constant appearing
in~\eqref{eq:factor}.

\begin{lemma}\label{lem:spatial}
Let $\alpha\in(0,2)$, $\theta>0$, $N\in\N$ and $\sigma\neq0$, and set
\begin{equation}\label{eq:Cdef}
C_{\alpha,\theta,N}
:=\sigma^{2}(2\pi)^{-N}\int_{\R^{N}}\bigl|E_{\alpha,\alpha}\bigl(-|\eta|^{\theta}\bigr)\bigr|^{2}
\dd\eta\ \in(0,\infty]
\end{equation}
(the dependence on the fixed parameter $\sigma$ is suppressed in the notation).
Then
\begin{equation}\label{eq:Cexplicit}
C_{\alpha,\theta,N}
=\frac{\sigma^{2}}{2^{N-1}\pi^{N/2}\,\theta\,\Gamma(N/2)}
\int_0^{\infty}u^{\frac N\theta-1}\bigl|E_{\alpha,\alpha}(-u)\bigr|^{2}\dd u .
\end{equation}
Moreover, $C_{\alpha,\theta,N}<\infty$ whenever $N<4\theta$. For $\alpha\neq1$, the condition
$N<4\theta$ is also necessary, while for $\alpha=1$ we have $C_{1,\theta,N}<\infty$ for every
$N$. The weaker sufficient condition $N<2\theta$, which is all that is needed below, already
follows from~\eqref{eq:ML-Ealpha}.
\end{lemma}

\begin{proof}
Passing to polar coordinates and then substituting $u=\rho^{\theta}$, we obtain
\begin{equation*}
\int_{\R^{N}}\bigl|E_{\alpha,\alpha}(-|\eta|^{\theta})\bigr|^{2}\dd\eta
=\omega_{N-1}\int_0^{\infty}\rho^{N-1}\bigl|E_{\alpha,\alpha}(-\rho^{\theta})\bigr|^{2}\dd\rho
=\frac{\omega_{N-1}}{\theta}\int_0^{\infty}u^{\frac N\theta-1}
\bigl|E_{\alpha,\alpha}(-u)\bigr|^{2}\dd u .
\end{equation*}
Since $\omega_{N-1}=2\pi^{N/2}/\Gamma(N/2)$ and
$(2\pi)^{-N}\omega_{N-1}=\bigl(2^{N-1}\pi^{N/2}\Gamma(N/2)\bigr)^{-1}$, we get
\eqref{eq:Cexplicit}. Positivity is clear: $\sigma\neq0$, $E_{\alpha,\alpha}(0)=1/\Gamma(\alpha)>0$
and $E_{\alpha,\alpha}$ is continuous, so the integrand is bounded below by a positive constant
near the origin.

Near $u=0$, the integrand behaves like $u^{N/\theta-1}$, which is integrable because $N>0$. Near
$u=\infty$, Lemma~\ref{lem:ML-bounds}(ii) gives $|E_{\alpha,\alpha}(-u)|^{2}\le C u^{-4}$.
Hence the integral converges provided $\tfrac N\theta-1-4<-1$, that is, $N<4\theta$. If moreover
$\alpha\neq1$, Lemma~\ref{lem:ML-bounds}(iii) provides the matching lower bound
$|E_{\alpha,\alpha}(-u)|^{2}\ge c\,u^{-4}$ for $u$ large, and we infer that the integral
diverges when $N\ge4\theta$. For $\alpha=1$, the integrand is $u^{N/\theta-1}e^{-2u}$, which is
integrable for every $N$. Finally, if we use only~\eqref{eq:ML-Ealpha} instead
of~\eqref{eq:ML-Ealpha-alpha}, we get $|E_{\alpha,\alpha}(-u)|^{2}\le Cu^{-2}$, and hence
convergence for $\tfrac N\theta-3<-1$, that is, for $N<2\theta$.
\end{proof}

\subsection{Two auxiliary estimates}
\label{ss:aux}

The closed forms~\eqref{eq:Lambda-closed} and~\eqref{eq:T-infty} rest on the following classical
integral. We include a short proof.

\begin{lemma}\label{lem:integral}
For $\nu\in(0,2)$ and $\varphi\in(0,\pi)$,
\begin{equation}\label{eq:integral}
\int_0^{\infty}\frac{x^{\nu-1}}{x^{2}+2x\cos\varphi+1}\dd x
=\frac{\pi\,\sin\bigl((1-\nu)\varphi\bigr)}{\sin(\nu\pi)\,\sin\varphi},
\end{equation}
where the right-hand side is understood as its limit $\frac{\varphi}{\sin\varphi}$ at $\nu=1$.
\end{lemma}

\begin{proof}
Both sides are analytic in $\nu$ in the strip $0<\operatorname{Re}\nu<2$. Indeed, the left-hand
side converges there, and the singularity of the right-hand side at $\nu=1$ is removable. Hence
it suffices to treat $\nu\in(0,1)$. For such $\nu$, both sides of
$\int_0^{\infty}x^{\nu-1}(x+w)^{-1}\dd x=\pi w^{\nu-1}/\sin(\nu\pi)$ (principal branch) are analytic
in $w\in\C\setminus(-\infty,0]$, and they agree for $w>0$ by the classical real formula. Hence the
identity holds for $w=e^{i\psi}$, $|\psi|<\pi$. Since
$(x^{2}+2x\cos\varphi+1)^{-1}=(2i\sin\varphi)^{-1}\bigl[(x+e^{-i\varphi})^{-1}-(x+e^{i\varphi})^{-1}\bigr]$,
we obtain
\begin{equation*}
\int_0^{\infty}\frac{x^{\nu-1}\dd x}{x^{2}+2x\cos\varphi+1}
=\frac{\pi}{\sin(\nu\pi)}\,\frac{e^{-i(\nu-1)\varphi}-e^{i(\nu-1)\varphi}}{2i\sin\varphi}
=\frac{\pi\sin\bigl((1-\nu)\varphi\bigr)}{\sin(\nu\pi)\sin\varphi}. \qedhere
\end{equation*}
\end{proof}

In Section~\ref{S5}, we also need an elementary decay estimate for Fourier transforms of
functions with a power singularity at the origin.

\begin{lemma}\label{lem:fourier-decay}
Let $a>0$, $T>0$ and $A>0$, and let $\varphi\in C^{1}((0,T])$ satisfy $|\varphi(u)|\le Au^{a-1}$
and $|\varphi'(u)|\le Au^{a-2}$ for $u\in(0,T]$. Then
$|\Fou[\varphi\mathbf 1_{(0,T)}](\tau)|\le AT^{a}/a$ for all $\tau$. Moreover,
\begin{equation*}
\bigl|\Fou[\varphi\mathbf 1_{(0,T)}](\tau)\bigr|
\le C_a\,A\Bigl(|\tau|^{-a}+|\tau|^{-1}T^{a-1}\bigl(1+\log(T|\tau|)\bigr)\Bigr),
\qquad |\tau|\ge 1/T,
\end{equation*}
with a constant $C_a$ depending only on $a$.
\end{lemma}

\begin{proof}
The first bound follows from $\int_0^{T}|\varphi|\le AT^{a}/a$. For $|\tau|\ge1/T$, we put
$\varepsilon:=1/|\tau|\le T$. The contribution of $(0,\varepsilon)$ is at most
$A\varepsilon^{a}/a=A|\tau|^{-a}/a$. On $[\varepsilon,T]$, we integrate by parts and get
\begin{equation*}
\int_{\varepsilon}^{T}e^{-i\tau u}\varphi(u)\dd u
=\Bigl[\frac{e^{-i\tau u}\varphi(u)}{-i\tau}\Bigr]_{\varepsilon}^{T}
+\frac{1}{i\tau}\int_{\varepsilon}^{T}e^{-i\tau u}\varphi'(u)\dd u .
\end{equation*}
The boundary terms are bounded by $|\tau|^{-1}A(T^{a-1}+\varepsilon^{a-1})
=A(|\tau|^{-1}T^{a-1}+|\tau|^{-a})$. The last integral is bounded by
$A|\tau|^{-1}\int_{\varepsilon}^{T}u^{a-2}\dd u$, which is at most $A|\tau|^{-a}/(1-a)$ if $a<1$,
equal to $A|\tau|^{-1}\log(T|\tau|)$ if $a=1$, and at most $A|\tau|^{-1}T^{a-1}/(a-1)$ if $a>1$.
Collecting terms, we obtain the claim.
\end{proof}

\subsection{The (Abel--)Caputo fractional derivative}
\label{ss:caputo}

We now recall the Caputo (or Abel--Caputo) derivative and the Laplace transform identities used
repeatedly below; see~\cite{KD,KST,IP,KM,DST,GL1}.

\begin{definition}
Let $\alpha>0$, and let $n=\lceil\alpha\rceil$ be the smallest integer $\ge\alpha$. The
\emph{Caputo fractional derivative} of order $\alpha$ of a function $f$ is
\begin{equation*}
\partial^{\alpha}f(t):=
\begin{cases}
\displaystyle\frac{1}{\Gamma(n-\alpha)}\int_{0}^{t}\frac{f^{(n)}(s)}{(t-s)^{\alpha+1-n}}\dd s,
& n-1<\alpha<n,\\[2ex]
\displaystyle\frac{\dd^{n}f}{\dd t^{n}}(t), & \alpha=n .
\end{cases}
\end{equation*}
If $f$ is not sufficiently smooth, $\partial^{\alpha}f$ is understood in the distributional
sense.
\end{definition}

Thus $n=1$ for $\alpha\in(0,1]$ and $n=2$ for $\alpha\in(1,2]$. This is the reason for the
additional initial condition~\eqref{BC3}.

\subsubsection*{Laplace transforms}
For suitable $f$ and $b\in\R$, the following identities hold (see \cite[Chapters~1--2]{IP} and
\cite{KST,GKMR}):
\begin{align}
\Lap\bigl[\partial^{\alpha}_tf\bigr](s)
&=s^{\alpha}(\Lap f)(s)-\sum_{j=0}^{n-1}s^{\alpha-1-j}f^{(j)}(0),
\qquad n-1<\alpha\le n,\label{eq:laplace1}\\[2pt]
\Lap\bigl[E_{\alpha}(b\,t^{\alpha})\bigr](s)&=\frac{s^{\alpha-1}}{s^{\alpha}-b},
\label{eq:laplace2}\\[2pt]
\Lap\bigl[t^{\alpha-1}E_{\alpha,\alpha}(-b\,t^{\alpha})\bigr](s)&=\frac{1}{s^{\alpha}+b}.
\label{eq:laplace3}
\end{align}
Identity~\eqref{eq:laplace1} is what makes the Caputo derivative convenient, since the initial
data entering the transform are the classical ones, $f(0),\dots,f^{(n-1)}(0)$. Under \eqref{BC1}
and~\eqref{BC3}, the sum in~\eqref{eq:laplace1} reduces to the single term $s^{\alpha-1}f(0)$ for
every $\alpha\in(0,2)$; this is the form used in Section~\ref{S3}.
Identities~\eqref{eq:laplace2}--\eqref{eq:laplace3} recover the Mittag-Leffler functions from
the resolvent denominators $s^{\alpha}\pm b$. Their combination produces the explicit
representation of Theorem~\ref{Thm1}.

\subsection{Space--time white noise}
\label{ss:wn}

Let $D=1+N$ and set $\Omega:=\Sch'(\R^{D})$, endowed with the weak-$*$ topology and the Borel
$\sigma$-algebra $\mathcal F:=\mathcal B(\Sch'(\R^{D}))$. The reference probability measure is
furnished by the Bochner--Minlos theorem; see~\cite[Theorem~2.1.1]{HOUZ}.

\begin{theorem}\label{thm:BM}
There exists a unique probability measure $\Prob$ on $\mathcal B(\Sch'(\R^{D}))$ such that
\begin{equation*}
\E\bigl[e^{i\langle\cdot,\phi\rangle}\bigr]
=\int_{\Sch'}e^{i\langle\omega,\phi\rangle}\dd\Prob(\omega)
=e^{-\frac12\|\phi\|^{2}},
\qquad \phi\in\Sch(\R^{D}),
\end{equation*}
where $\langle\omega,\phi\rangle:=\omega(\phi)$ and
$\|\phi\|^{2}:=\|\phi\|_{L^{2}(\R^{D})}^{2}$.
\end{theorem}

We call
$(\Omega,\mathcal F,\Prob)=\bigl(\Sch'(\R^{D}),\mathcal B(\Sch'(\R^{D})),\Prob\bigr)$
the \emph{white noise probability space}, and $\Prob$ the \emph{white noise measure}, or the
normalized Gaussian measure on $\Sch'(\R^{D})$. Differentiating the characteristic functional
of Theorem~\ref{thm:BM} (or using~\cite[Lemma~2.1.2]{HOUZ}), we obtain, for every
$\phi\in\Sch(\R^{D})$,
\begin{equation*}
\E\bigl[\langle\omega,\phi\rangle\bigr]=0,
\qquad
\E\bigl[\langle\omega,\phi\rangle^{2}\bigr]=\|\phi\|^{2}.
\end{equation*}
This is the It\^o isometry at the level of the canonical pairing. By density, the pairing
extends to all $\phi\in L^{2}(\R^{D})$, as a limit in $L^{2}(\Prob)$ that does not depend on the
approximating sequence~\cite[(2.1.9)]{HOUZ}.

For $y=(y_{1},\dots,y_{D})\in\R^{D}$, we set
\begin{equation*}
\widetilde\bb(y):=\bigl\langle\omega,\chi_{[0,y_{1}]\times\cdots\times[0,y_{D}]}\bigr\rangle,
\end{equation*}
with the convention $[0,y_{i}]:=[y_{i},0]$ when $y_{i}<0$. By Kolmogorov's continuity theorem,
this process admits a continuous modification $\bb(y,\omega)$, the $D$-parameter Brownian motion;
see~\cite[(2.1.10)--(2.1.13)]{HOUZ}.

\begin{definition}\label{def:Bsheet}
A centered Gaussian process $\{\bb(y,\omega)\}_{y\in\R^{D}}$ is called a
\emph{$D$-parameter Brownian motion} if:
\begin{itemize}[leftmargin=1.6em,itemsep=2pt]
\item $\bb(0,\cdot)=0$ almost surely;
\item $y\mapsto\bb(y,\omega)$ is almost surely continuous;
\item $\E[\bb(y)\bb(y')]=\prod_{i=1}^{D}(y_{i}\wedge y'_{i})$ for all $y,y'\in\R_{+}^{D}$;
\item for general $y,y'\in\R^{D}$,
$\E[\bb(y)\bb(y')]=\prod_{i=1}^{D}\int_{\R}\chi_{[0,y_{i}]}(u)\chi_{[0,y'_{i}]}(u)\dd u$,
with the same convention for negative arguments.
\end{itemize}
\end{definition}

The last covariance agrees with~\cite[(2.1.12)]{HOUZ}, where signed indicators are used, because
$\chi_{[0,y_{i}]}$ and $\chi_{[0,y'_{i}]}$ can overlap only when $y_{i}$ and $y'_{i}$ have the
same sign.

For $D=1$, this is standard Brownian motion on $\R_{+}$; for $D\ge2$, the process is called the
\emph{Brownian sheet}. The construction immediately yields the $D$-parameter Wiener--It\^o
integral~\cite[(2.1.14)]{HOUZ}: for $\phi\in L^{2}(\R^{D})$, we set
\begin{equation*}
\int_{\R^{D}}\phi(y)\,\bb(\dd y,\omega):=\langle\omega,\phi\rangle .
\end{equation*}

We now specialize to $D=1+N$, and we write $\bb(t,x)$, $t\ge0$, $x\in\R^{N}$, for the
space--time Brownian sheet. Its distributional space--time derivative is the
\emph{space--time white noise}
\begin{equation}\label{white-noise}
\bw(t,x):=\frac{\partial}{\partial t}\,
\frac{\partial^{N}\bb(t,x)}{\partial x_{1}\cdots\partial x_{N}} ,
\end{equation}
which is an element of $\Sch'(\R^{1+N})$ for $\Prob$-a.e.\ $\omega$. For $N=0$, it reduces to
the classical $\bw(t)=\tfrac{\dd}{\dd t}\bb(t)$.

The process~\eqref{white-noise} may also be regarded as an element of the Hida space
$(\Sch)^{*}$ of stochastic distributions: in the notation of~\cite[(2.2.8), (2.2.10) and
Definition~2.3.9]{HOUZ}, it is the singular white noise
$\bw(y)=\sum_{k\ge1}\eta_k(y)\langle\omega,\eta_k\rangle$, $y\in\R^{D}$, where $(\eta_k)_{k\ge1}$ is
the Hermite basis of $L^{2}(\R^{D})$, and $\bw(y)\in(\Sch)^{*}$ for every
$y$~\cite[Proposition~2.3.10]{HOUZ}. In that setting, the It\^o--Skorokhod integral admits the
Wick-product representation
\begin{equation}\label{Ito-Skorohod}
\int_{0}^{T}\!\!\int_{\R^{N}}f(t,x,\omega)\,\bb(\dd t,\dd x)
=\int_{0}^{T}\!\!\int_{\R^{N}}f(t,x,\omega)\diamond\bw(t,x)\dd t\dd x,
\end{equation}
where $\diamond$ denotes the Wick product. For one-parameter white noise, \eqref{Ito-Skorohod} is
proved in~\cite[Theorem~2.5.9]{HOUZ} for every Skorokhod-integrable integrand, following
Benth~\cite{Benth}; earlier versions are due to Lindstr{\o}m, {\O}ksendal and
Ub{\o}e~\cite{LindstromUboe} and, in terms of the adjoint operator $\partial_t^{*}$, to Hida, Kuo,
Potthoff and Streit~\cite[Theorem~8.7 and Section~8.C]{HKPS}. We use it only for deterministic
integrands, in which case it reads
\begin{equation}\label{Wiener-integral}
\int_{0}^{T}\!\!\int_{\R^{N}}f(t,x)\,\bb(\dd t,\dd x)
=\int_{0}^{T}\!\!\int_{\R^{N}}f(t,x)\,\bw(t,x)\dd t\dd x,
\end{equation}
and this is the interpretation of stochastic integration adopted throughout.
Identity~\eqref{Wiener-integral} holds in every parameter dimension: for $f\in L^{2}(\R^{D})$,
both sides have the same chaos expansion $\sum_{k\ge1}(f,\eta_k)\langle\omega,\eta_k\rangle$, by
the definition of $\bw$ above and~\cite[(2.1.14)]{HOUZ}. In particular, for
$f\in L^{2}([0,T]\times\R^{N})$, the It\^o isometry reads
\begin{equation}\label{eq:Ito-isometry}
\E\Bigl[\Bigl(\int_0^{T}\!\!\int_{\R^{N}}f(t,x)\,\bb(\dd t,\dd x)\Bigr)^{\!2}\Bigr]
=\int_0^{T}\!\!\int_{\R^{N}}|f(t,x)|^{2}\dd t\dd x,
\end{equation}
and the left-hand side is the second moment of a centered Gaussian random variable.
Identity~\eqref{eq:Ito-isometry} underlies all the $L^{2}$ computations of Section~\ref{S3}.

\subsection{Gaussian noise that is fractional in time and colored in space}
\label{ss:noise-prelim}

We now give the construction behind Definition~\ref{def:noise}. Let $H\in(0,1)$, let $\mu\neq0$ be a
symmetric tempered measure on $\R^{N}$, and let $c_H$ and $w_H$ be as in
Subsection~\ref{ss:main}. Since $1-2H>-1$, the measure
$\nu_{H,\mu}(\dd\tau,\dd\xi):=w_H(\tau)\dd\tau\,\mu(\dd\xi)$ is locally finite, tempered and
symmetric. Hence the right-hand side of~\eqref{eq:frac-isometry} is a well-defined positive
semi-definite form, and such a Gaussian family exists. Let $\Hs_{H,\mu}$ be the completion of
$\Sch(\R^{1+N})$ for this form, after taking the quotient by its kernel. The space--time Fourier
transform maps $\Sch$ onto $\Sch$, and $\Sch$ is dense in $L^{2}(\nu_{H,\mu})$ because it contains
$C_c^{\infty}(\R^{1+N})$ and $\nu_{H,\mu}$ is locally finite. It follows that the map $\phi\mapsto\widetilde\phi$ extends to an
isometric isomorphism of $\Hs_{H,\mu}$ onto the closed subspace of $L^{2}(\nu_{H,\mu})$ consisting
of the functions $\Phi$ with $\Phi(-\tau,-\xi)=\overline{\Phi(\tau,\xi)}$. (Real test functions
are recovered by taking real parts, which is legitimate because $\nu_{H,\mu}$ is symmetric.)
As a consequence, every real deterministic tempered distribution $K$ on $\R^{1+N}$ whose
space--time Fourier transform is a function in $L^{2}(\nu_{H,\mu})$ has a Wiener integral $W(K)$.
This is a centered Gaussian random variable with
$\E|W(K)|^{2}=\|\widetilde K\|_{L^{2}(\nu_{H,\mu})}^{2}$, and we are in the setting of
\cite{Dalang1999,BalanTudor2008,GSS2024}.

\begin{example}\label{ex:noises}
\begin{enumerate}[leftmargin=2.4em,itemsep=3pt]
\item[(a)] \emph{Space--time white noise.} Take $H=\frac12$ and $\mu(\dd\xi)=(2\pi)^{-N}\dd\xi$.
By Plancherel's identity, we get
$\langle\phi,\psi\rangle_{H,\mu}=(2\pi)^{-1-N}\int\widetilde\phi\,\overline{\widetilde\psi}
=\int\phi\psi$, so $W^{H,\mu}$ is the noise of \textbf{(A2)}.
\item[(b)] \emph{Fractional Brownian sheet.} Let $H$ (time) and
$\mathbf H=(H_1,\dots,H_N)\in(0,1)^{N}$ (space) be Hurst indices, and let
$\mu_{\mathbf H}(\dd\xi):=\prod_{j=1}^{N}c_{H_j}|\xi_j|^{1-2H_j}\dd\xi$. Then
$W(\mathbf 1_{[0,t]\times[0,x]})$ is a fractional Brownian sheet $\bb^{\mathbf H}(t,x)$ with
covariance $R_H(t,s)\prod_{j}R_{H_j}(x_j,y_j)$, where
$R_{H}(u,v)=\frac12(|u|^{2H}+|v|^{2H}-|u-v|^{2H})$. This follows from the one-dimensional spectral
representation of fractional Brownian motion \cite{PT2000}, \cite{SamorodnitskyTaqqu} by
tensorization; see also \cite{SSX2020,GSS2024}. For $H\in(\frac12,1)$, \eqref{eq:frac-isometry}
can be rewritten in the time domain with the kernel $H(2H-1)|s-r|^{2H-2}$. This is the form used
in \cite{BalanTudor2008,Hach1}. For $H<\frac12$, no such pointwise kernel exists.
\item[(c)] \emph{Riesz kernels.} Take $\mu(\dd\xi)=|\xi|^{\kappa-N}\dd\xi$ with $0<\kappa<N$,
which corresponds to the spatial covariance $C_{N,\kappa}|x|^{-\kappa}$; cf.~\cite{BalanTudor2008}.
\end{enumerate}
In the sense of Theorem~\ref{thm:general}, the measures in (a)--(c) are homogeneous of orders
$\kappa_\mu=N$, $\sum_{j}(2-2H_j)$ and $\kappa$, respectively.
\end{example}

\section{Proofs of the results for white noise}
\label{S3}

\subsection{The resolvent kernel}

We first record the scaling property of the kernel $G_{\alpha,\theta}$ of
Definition~\ref{def:kernel}.

\begin{lemma}\label{lem:selfsim}
For every $\lambda>0$, $s>0$ and $\xi\in\R^{N}$,
\begin{equation*}
\widehat G_{\alpha,\theta}\bigl(\lambda s,\lambda^{-\alpha/\theta}\xi\bigr)
=\lambda^{\alpha-1}\,\widehat G_{\alpha,\theta}(s,\xi).
\end{equation*}
Consequently, for every $s>0$,
\begin{equation}\label{eq:scaling}
\int_{\R^{N}}\bigl|E_{\alpha,\alpha}\bigl(-s^{\alpha}|\xi|^{\theta}\bigr)\bigr|^{2}\dd\xi
=s^{-\alpha N/\theta}\int_{\R^{N}}
\bigl|E_{\alpha,\alpha}\bigl(-|\eta|^{\theta}\bigr)\bigr|^{2}\dd\eta .
\end{equation}
\end{lemma}

\begin{proof}
The first identity follows at once from~\eqref{eq:fourierG}, since
$(\lambda s)^{\alpha}|\lambda^{-\alpha/\theta}\xi|^{\theta}=s^{\alpha}|\xi|^{\theta}$.
For~\eqref{eq:scaling}, we put $\eta=s^{\alpha/\theta}\xi$, so that
$\dd\xi=s^{-\alpha N/\theta}\dd\eta$ and $s^{\alpha}|\xi|^{\theta}=|\eta|^{\theta}$.
\end{proof}

\subsection{Proof of Theorem~\ref{Thm1}}

\begin{proof}[Proof of Theorem~\ref{Thm1}]
We argue by integral transforms. We first take the Laplace and Fourier transforms of the
equation, then we invert the Laplace transform, and finally we invert the Fourier transform and
identify the stochastic convolution. All transforms act on $(\Sch)^{*}$-valued generalized
fields of the class $\mathcal K$, which is legitimate under \textbf{(A3)}; see~\cite[Chapter~2]{HOUZ}
for the underlying calculus and Remark~\ref{rmk:Thm1-framework} below.

Let $\bz\in\mathcal K$ solve \eqref{Main-eq}--\eqref{BC3}. We apply the Laplace transform in $t$ and use
\eqref{eq:laplace1}, together with $\bz(0,x)=\delta_0(x)$ and, when $\alpha\in(1,2)$,
$\partial_t\bz(0,x)=0$. We obtain
\begin{equation*}
s^{\alpha}\widetilde\bz(s,x)-s^{\alpha-1}\delta_0(x)
=-(-\Delta)^{\theta/2}\widetilde\bz(s,x)+\sigma\widetilde\bw(s,x).
\end{equation*}
Applying next the spatial Fourier transform, and using \eqref{eq:fracLap-Fourier} together with
$\widehat{\delta_0}\equiv1$, we get
$s^{\alpha}\widehat\bz(s,y)-s^{\alpha-1}=-|y|^{\theta}\widehat\bz(s,y)+\sigma\widehat\bw(s,y)$.
It follows that
\begin{equation}\label{eq:resolvent}
\widehat\bz(s,y)=\frac{s^{\alpha-1}}{s^{\alpha}+|y|^{\theta}}
+\frac{\sigma\,\widehat\bw(s,y)}{s^{\alpha}+|y|^{\theta}} .
\end{equation}
The two terms on the right-hand side of \eqref{eq:resolvent} are the response to the initial
datum and the response to the forcing, respectively. Note that the resolvent
$(s^{\alpha}+|y|^{\theta})^{-1}$ is the same in both.

To invert the Laplace transform, we use \eqref{eq:laplace2} with $b=-|y|^{\theta}$, which gives
$\Lap^{-1}\bigl[s^{\alpha-1}(s^{\alpha}+|y|^{\theta})^{-1}\bigr](t)
=E_{\alpha}\bigl(-t^{\alpha}|y|^{\theta}\bigr)$. Moreover, \eqref{eq:laplace3} gives
\begin{equation}\label{eq:Adef}
A(t,y):=\Lap^{-1}\Bigl[\frac{1}{s^{\alpha}+|y|^{\theta}}\Bigr](t)
=t^{\alpha-1}E_{\alpha,\alpha}\bigl(-t^{\alpha}|y|^{\theta}\bigr)
=\sum_{k=0}^{\infty}\frac{(-t^{\alpha}|y|^{\theta})^{k}\,t^{\alpha-1}}{\Gamma(\alpha(k+1))},
\end{equation}
so that $A(t,y)=\widehat G_{\alpha,\theta}(t,y)$ in the notation of
Definition~\ref{def:kernel}. By the convolution rule for the Laplace transform, the second term
of \eqref{eq:resolvent} is the transform of $\sigma\int_0^{t}A(t-r,y)\,\widehat\bw(r,y)\dd r$.
We conclude that
\begin{equation}\label{eq:Z-Fourier}
\widehat\bz(t,y)=E_{\alpha}\bigl(-t^{\alpha}|y|^{\theta}\bigr)
+\sigma\int_0^{t}A(t-r,y)\,\widehat\bw(r,y)\dd r .
\end{equation}

We now apply $\Fou^{-1}$ to~\eqref{eq:Z-Fourier}. The first term yields the deterministic
contribution $\bz_1(t,x)=\Fou^{-1}\bigl[E_{\alpha}(-t^{\alpha}|\cdot|^{\theta})\bigr](x)$ of the
statement. For the second term, we use the convolution theorem $\Fou(f*g)=\Fou f\cdot\Fou g$.
Since the kernel $A$ is deterministic, $\Fou^{-1}$ commutes with the Wiener--It\^o integral; on the
level of $S$-transforms, both operations act on the test function only. We obtain
\begin{align*}
&\Fou^{-1}\Bigl[\int_0^{t}A(t-r,\cdot)\widehat\bw(r,\cdot)\dd r\Bigr](x)
=\int_0^{t}\!\!\int_{\R^{N}}
\bigl(\Fou^{-1}A(t-r,\cdot)\bigr)(x-z)\,\bw(r,z)\dd z\dd r\\
&\qquad=(2\pi)^{-N}\int_0^{t}\!\!\int_{\R^{N}}
\Bigl(\int_{\R^{N}}e^{i(x-z)\cdot y}A(t-r,y)\dd y\Bigr)\bw(r,z)\dd z\dd r .
\end{align*}
Identifying $\bw(r,z)\dd z\dd r=\bb(\dd r,\dd z)$ through~\eqref{Wiener-integral} and
recalling~\eqref{eq:Adef}, we arrive at the formula for $\bz_2$ in the statement. In compact form,
\begin{equation}\label{eq:Z2-kernel}
\bz_2(t,x)=\sigma\int_0^{t}\!\!\int_{\R^{N}}G_{\alpha,\theta}(t-r,x-z)\,\bb(\dd r,\dd z).
\end{equation}
The above chain of identities shows that any solution in $\mathcal K$ must be given
by~\eqref{Sol}, which proves uniqueness. Conversely, reversing the transforms, one checks
that $\bz=\bz_1+\bz_2$ belongs to $\mathcal K$ and solves \eqref{Main-eq}--\eqref{BC3} in $\Sch'$.
We omit the details of this verification.
\end{proof}

\begin{remark}\rm \label{rmk:Thm1-framework}
The argument above is a transform calculus in the spirit of~\cite{Hach,Hach1,HOUZ}, carried out in
the class $\mathcal K$ introduced before Theorem~\ref{Thm1} (extended by zero to $t<0$). Within
this class, the $S$-transform turns~\eqref{Main-eq} into a family of deterministic problems indexed
by the test function, and the identities used above follow from the characterization of
$(\Sch)^{*}$ through the $S$-transform~\cite[Theorem~4.38]{HKPS}, applied for each fixed test
function. This characterization is stated in~\cite{HKPS} for white noise indexed by $\R$; for
white noise indexed by $\R^{D}$, the corresponding statement for the Kondratiev space
$(\Sch)_{-1}\supset(\Sch)^{*}$ is~\cite[Theorem~2.6.11]{HOUZ}, combined with the relation between
the Hermite transform and the $S$-transform in~\cite[Theorem~2.7.10]{HOUZ}. In particular, an
element of $(\Sch)^{*}$ is uniquely determined by its $S$-transform. We stress that none of the results below depends on
Theorem~\ref{Thm1}. They concern only the stochastic convolution $\bz_2$ given by~\eqref{eq:Z2-kernel}, which
may equally be taken as the definition of the stochastic part of the solution, in agreement with
Walsh's and Dalang's theory~\cite{Walsh1986,Dalang1999}.
\end{remark}

\subsection{Proof of Theorem~\ref{Thm2}}

\begin{proof}[Proof of Theorem~\ref{Thm2}]
Write $\bz=\bz_1+\bz_2$ as in Theorem~\ref{Thm1}. Since $\bz_1$ is deterministic, mildness in
the sense of Definition~\ref{Mild} amounts to
\begin{equation}\label{eq:mild-equiv}
\E\bigl[|\bz_2(t,x)|^{2}\bigr]<\infty
\qquad\text{for every }t>0,\ x\in\R^{N}.
\end{equation}

We begin with an exact $L^{2}$ formula. By~\eqref{eq:Z2-kernel}, $\bz_2(t,x)=\sigma\langle\omega,
K_{t,x}\rangle$, where $K_{t,x}(r,z):=G_{\alpha,\theta}(t-r,x-z)\mathbf 1_{(0,t)}(r)$ is a
tempered distribution on $\R^{1+N}$. Its partial Fourier transform in $z$ is the function
$k_{t,x}(r,\xi)=e^{-i\xi\cdot x}g(t-r,\xi)\mathbf 1_{(0,t)}(r)$, where
$g(s,\xi)=s^{\alpha-1}E_{\alpha,\alpha}(-s^{\alpha}|\xi|^{\theta})$; it is measurable and bounded by
$C(t-r)^{\alpha-1}$, hence locally integrable and of polynomial growth. We use two facts. First, an
element $\langle\omega,F\rangle$ of the first chaos in $(\Sch)^{*}$, with $F\in\Sch'(\R^{1+N})$,
belongs to $L^{2}(\Omega)$ if and only if $F\in L^{2}(\R^{1+N})$, and then
$\E|\langle\omega,F\rangle|^{2}=\|F\|_{L^{2}}^{2}$. Indeed, let $(\eta_k)_{k\ge1}$ be the Hermite
basis of $L^{2}(\R^{1+N})$ \cite[(2.2.8)]{HOUZ}. Then $\langle\omega,F\rangle$ is the formal
first-chaos expansion $\sum_{k\ge1}\langle F,\eta_k\rangle\langle\omega,\eta_k\rangle$, in which
$\langle\omega,\eta_k\rangle$ are the first-order elements of the Wiener--It\^o basis
\cite[(2.2.10)]{HOUZ}. Since the Hermite coefficients of $F$ have polynomial growth
\cite[Theorem~2.3.1(b)]{HOUZ}, this expansion defines an element of $(\Sch)^{*}$
\cite[Definition~2.3.2]{HOUZ}. By the Wiener--It\^o chaos expansion theorem
\cite[Theorem~2.2.4]{HOUZ}, it belongs to $L^{2}(\Omega)$ if and only if
$\sum_{k}\langle F,\eta_k\rangle^{2}<\infty$, and then its second moment equals this sum.
By~\cite[Theorem~2.3.1(b)]{HOUZ} and Parseval's identity, this holds if and only if $F\in L^{2}$,
and the sum equals $\|F\|_{L^{2}}^{2}$. (For the same statement in terms of the
$S$-transform, see~\cite[Theorem~2.7 and Proposition~4.18]{HKPS}.) Second, the partial Fourier transform in $z$ is an isomorphism of
$\Sch'(\R^{1+N})$ that is unitary on $L^{2}(\R^{1+N})$ up to the factor $(2\pi)^{-N}$, so that
$F\in L^{2}$ if and only if its partial Fourier transform is square integrable. Applying these facts
to $F=K_{t,x}$, we obtain the identity in $[0,\infty]$
\begin{equation}\label{eq:EZ2-Fourier}
\E\bigl[|\bz_2(t,x)|^{2}\bigr]
=\sigma^{2}(2\pi)^{-N}\int_0^{t}\!\!\int_{\R^{N}}
s^{2\alpha-2}\bigl|E_{\alpha,\alpha}\bigl(-s^{\alpha}|\xi|^{\theta}\bigr)\bigr|^{2}
\dd\xi\dd s,
\end{equation}
where the left-hand side is set equal to $+\infty$ when $\bz_2(t,x)\notin L^{2}(\Omega)$. The
integrand is nonnegative and jointly measurable. Hence Tonelli's theorem applies throughout, and no
integrability needs to be presupposed. In particular, the order of
integration in $(s,\xi)$ is immaterial, and the right-hand side does not depend on $x$.
By Lemmas~\ref{lem:selfsim} and~\ref{lem:spatial}, we have
$\widehat G_{\alpha,\theta}(s,\cdot)\in L^{2}(\R^{N})$ for one $s>0$ if and only if this holds
for all $s>0$, if and only if $C_{\alpha,\theta,N}<\infty$, that is, if and only if
$N<4\theta$ when $\alpha\neq1$ (and for every $N$ when $\alpha=1$).
 In that case, the kernel $G_{\alpha,\theta}(s,\cdot)$
is a genuine $L^{2}$ function, and Plancherel's identity shows that \eqref{eq:EZ2-Fourier} equals
$\sigma^{2}\int_0^{t}\!\int_{\R^{N}}|G_{\alpha,\theta}(s,y)|^{2}\dd y\dd s$. In other words, it is
the usual It\^o isometry~\eqref{eq:Ito-isometry} applied to~\eqref{eq:Z2-kernel}.

Inserting the scaling identity~\eqref{eq:scaling} of Lemma~\ref{lem:selfsim}
into~\eqref{eq:EZ2-Fourier} separates the time and space variables, and we obtain the exact
factorization
\begin{equation}\label{eq:factor}
\E\bigl[|\bz_2(t,x)|^{2}\bigr]
=C_{\alpha,\theta,N}\int_0^{t}s^{\,2\alpha-2-\alpha N/\theta}\dd s ,
\end{equation}
where $C_{\alpha,\theta,N}$ is the spatial constant~\eqref{eq:Cdef} of Lemma~\ref{lem:spatial}.
By Lemma~\ref{lem:spatial}, $C_{\alpha,\theta,N}>0$, and this is exactly where the hypothesis
$\sigma\neq0$ enters. Therefore mildness is equivalent to the finiteness of $C_{\alpha,\theta,N}$
together with the integrability of $s\mapsto s^{2\alpha-2-\alpha N/\theta}$ near $s=0$.

The spatial factor is harmless in the regime of interest. By Lemma~\ref{lem:spatial},
$C_{\alpha,\theta,N}<\infty$ as soon as
\begin{equation}\label{eq:Cfinite}
N<4\theta ,
\end{equation}
and already as soon as $N<2\theta$ if we use only the elementary bound \eqref{eq:ML-Ealpha}. We
record for later use the implication
\begin{equation}\label{eq:master-implies}
N<\theta\Bigl(2-\frac1\alpha\Bigr)
\ \Longrightarrow\
N<\tfrac32\theta<2\theta<4\theta ,
\end{equation}
which holds because $\alpha<2$ forces $2-\frac1\alpha<\frac32$. Thus \eqref{eq:master} always
implies~\eqref{eq:Cfinite}, and the spatial factor is finite whenever~\eqref{eq:master} holds.

Assume now that~\eqref{eq:master} holds. Then $C_{\alpha,\theta,N}<\infty$
by~\eqref{eq:master-implies}. Moreover, the time integral in~\eqref{eq:factor} converges if and
only if its exponent exceeds $-1$. This gives the chain of equivalences
$2\alpha-2-\frac{\alpha N}{\theta}>-1\iff2\alpha-1>\frac{\alpha N}{\theta}\iff(2\theta-N)\alpha>\theta$,
which is precisely~\eqref{eq:master}. In that case,
$\int_0^{t}s^{2\alpha-2-\alpha N/\theta}\dd s=t^{\kappa}/\kappa$ with $\kappa$ as
in~\eqref{eq:variance}, and \eqref{eq:variance} follows from~\eqref{eq:factor}. This proves
sufficiency, together with the explicit variance.

Conversely, suppose that \eqref{eq:master} fails, that is, $2\alpha-2-\alpha N/\theta\le-1$.
Since $E_{\alpha,\alpha}(0)=1/\Gamma(\alpha)>0$ and $E_{\alpha,\alpha}$ is continuous, there are
$r_{0}\in(0,1)$ and $c_{0}>0$ such that $|E_{\alpha,\alpha}(-|\eta|^{\theta})|\ge c_{0}$
whenever $|\eta|\le r_{0}$. Hence, for every $s\in(0,t]$, the exact identity~\eqref{eq:scaling}
yields
\begin{equation*}
\int_{\R^{N}}\bigl|E_{\alpha,\alpha}\bigl(-s^{\alpha}|\xi|^{\theta}\bigr)\bigr|^{2}\dd\xi
\ \ge\ s^{-\alpha N/\theta}\int_{|\eta|\le r_{0}}c_{0}^{2}\dd\eta
\ =\ c\,s^{-\alpha N/\theta},
\qquad c:=c_{0}^{2}\,\frac{\omega_{N-1}r_{0}^{N}}{N}>0 .
\end{equation*}
Substituting this lower bound into~\eqref{eq:EZ2-Fourier}, and recalling that $\sigma\neq0$, we
get
\begin{equation*}
\E\bigl[|\bz_2(t,x)|^{2}\bigr]
\ \ge\ \sigma^{2}(2\pi)^{-N}c\int_0^{t}s^{\,2\alpha-2-\alpha N/\theta}\dd s
\ =\ +\infty ,
\end{equation*}
since the exponent of the last integrand is $\le-1$. This proves necessity. Note that only a
\emph{lower} bound on the spatial integral has been used. Hence the argument also covers the
degenerate case $N\ge4\theta$, in which (for $\alpha\neq1$) the spatial constant is itself
infinite and $G_{\alpha,\theta}(s,\cdot)$ is a genuine distribution rather than an $L^{2}$
function. This is precisely why we set up \eqref{eq:EZ2-Fourier} on the Fourier side.

Items (a)--(d) follow from the elementary monotonicity of $\alpha\mapsto2-\frac1\alpha$ on
$(0,2)$. We have $2-\tfrac1\alpha\le0$ if and only if $\alpha\le\tfrac12$,
$2-\tfrac1\alpha\in(0,1)$ if and only if $\alpha\in(\tfrac12,1)$, $2-\tfrac1\alpha=1$ if and only
if $\alpha=1$, and $2-\tfrac1\alpha\in(1,\tfrac32)$ if and only if $\alpha\in(1,2)$. In (b), the
additional statement for $\theta=2$ follows because $4-\tfrac2\alpha\in(1,2)$ exactly when
$\alpha\in(\tfrac23,1)$, so $N=1$ is the only admissible integer.
\end{proof}

\begin{proof}[Proof of Corollary~\ref{cor:Nmax}]
By Theorem~\ref{Thm2}, the admissible dimensions are the integers $N\ge1$ with
$N<\theta\gamma_\alpha$. If $\theta\gamma_\alpha\le1$, there is no such integer. Otherwise, the
largest one is $\lceil\theta\gamma_\alpha\rceil-1$. Indeed, for a real $\rho>1$, the largest
integer strictly below $\rho$ is $\lceil\rho\rceil-1$; it equals $\lfloor\rho\rfloor$ when $\rho$
is not an integer, and $\rho-1$ when it is. The values for $\theta=2$ follow by evaluating
$\lceil4-\tfrac2\alpha\rceil-1$.
\end{proof}

\subsection{Proof of Theorem~\ref{Thm3}}

\begin{proof}[Proof of Theorem~\ref{Thm3}]
Throughout the proof, $\gamma_\alpha=2-\frac1\alpha>0$, which is exactly the assumption
$\alpha>\frac12$. We put $f_\alpha(u):=u^{\alpha-1}E_{\alpha,\alpha}(-u^{\alpha})$ for $u>0$.
The substitution $v=u^{\alpha}$ gives
\begin{equation}\label{eq:Lambda-f}
\Lambda_\alpha(R)=\alpha\int_0^{R^{1/\alpha}}f_\alpha(u)^{2}\dd u ,\qquad 0<R\le\infty .
\end{equation}

We first prove (i). Near $u=0$, we have $f_\alpha(u)^{2}\sim\Gamma(\alpha)^{-2}u^{2\alpha-2}$,
which is integrable because $\alpha>\frac12$. Near $u=\infty$, \eqref{eq:ML-Ealpha-alpha} gives
$f_\alpha(u)^{2}\le Cu^{-2\alpha-2}$. Hence $f_\alpha\in L^{1}(0,\infty)\cap L^{2}(0,\infty)$ and
$\Lambda_\alpha(\infty)<\infty$. Since $f_\alpha\in L^{1}$, its Fourier transform (with $f_\alpha$
extended by zero to $u<0$) is the boundary value on the imaginary axis of its Laplace transform.
By~\eqref{eq:laplace3} with $b=1$ and dominated convergence, we infer that
$\widehat{f_\alpha}(\tau)=(1+(i\tau)^{\alpha})^{-1}$. Moreover,
$|1+(i\tau)^{\alpha}|^{2}=1+2|\tau|^{\alpha}\cos\frac{\pi\alpha}{2}+|\tau|^{2\alpha}$. Using
Plancherel's identity,~\eqref{eq:Lambda-f} and the substitution $x=\tau^{\alpha}$, we get
\begin{equation*}
\Lambda_\alpha(\infty)=\frac{\alpha}{2\pi}\int_{\R}\frac{\dd\tau}{|1+(i\tau)^{\alpha}|^{2}}
=\frac{1}{\pi}\int_0^{\infty}\frac{x^{\frac1\alpha-1}\dd x}{x^{2}+2x\cos\frac{\pi\alpha}{2}+1}.
\end{equation*}
Lemma~\ref{lem:integral} with $\nu=\frac1\alpha\in(\frac12,2)$ and
$\varphi=\frac{\pi\alpha}{2}\in(0,\pi)$ then yields~\eqref{eq:Lambda-closed}, because
$(1-\frac1\alpha)\frac{\pi\alpha}{2}=\frac{\pi(\alpha-1)}{2}$. At $\alpha=1$, the integrand is
$e^{-2u}$ and $\Lambda_1(\infty)=\frac12$, which is also the limit of the right-hand side
of~\eqref{eq:Lambda-closed}.

We next derive the closed formula~\eqref{eq:spectral}. Fix $\xi\neq0$ and put
$\rho:=|\xi|^{\theta}>0$. In the integral defining $\Psi_t(\xi)$, we substitute $v=s^{\alpha}\rho$,
so that $s=(v/\rho)^{1/\alpha}$ and
$\dd s=\tfrac1\alpha\rho^{-1/\alpha}v^{\frac1\alpha-1}\dd v$. Since
$s^{2\alpha-2}=(v/\rho)^{2-\frac2\alpha}$, we obtain
\begin{equation*}
s^{2\alpha-2}\dd s
=\frac1\alpha\,v^{\,2-\frac2\alpha+\frac1\alpha-1}\,
\rho^{\,-2+\frac2\alpha-\frac1\alpha}\dd v
=\frac1\alpha\,v^{\,1-\frac1\alpha}\,\rho^{-\gamma_\alpha}\dd v .
\end{equation*}
The upper limit $s=t$ becomes $v=t^{\alpha}\rho$, and \eqref{eq:spectral} follows. The
asymptotic statement in (ii) is then immediate from~\eqref{eq:spectral}, since
$\Lambda_\alpha(R)\to\Lambda_\alpha(\infty)$ as $R\to\infty$.

For the two-sided bound~\eqref{eq:Psi-two-sided}, we choose $r_{1}=r_{1}(\alpha)\in(0,1]$ so small
that $\frac{1}{2\Gamma(\alpha)}\le|E_{\alpha,\alpha}(-v)|\le\frac{2}{\Gamma(\alpha)}$ for
$0\le v\le r_{1}$. This is possible because $E_{\alpha,\alpha}$ is continuous and
$E_{\alpha,\alpha}(0)=1/\Gamma(\alpha)>0$. We write $R:=t^{\alpha}|\xi|^{\theta}$ and observe that
$t^{2\alpha-1}=t^{\alpha\gamma_\alpha}=R^{\gamma_\alpha}|\xi|^{-\theta\gamma_\alpha}$. If
$R\ge r_{1}$, then $\Lambda_\alpha(r_1)\le\Lambda_\alpha(R)\le\Lambda_\alpha(\infty)$, so that
$\Psi_t(\xi)\asymp|\xi|^{-\theta\gamma_\alpha}$. In this regime we also have
$\min\{t^{2\alpha-1},|\xi|^{-\theta\gamma_\alpha}\}\ge\min\{1,r_1^{\gamma_\alpha}\}
|\xi|^{-\theta\gamma_\alpha}$. If $R\le r_{1}$, then on $[0,R]\subset[0,r_1]$ we have
\begin{equation*}
\frac{1}{4\Gamma(\alpha)^{2}}\,\frac{R^{\gamma_\alpha}}{\gamma_\alpha}
\ \le\ \Lambda_\alpha(R)\ \le\
\frac{4}{\Gamma(\alpha)^{2}}\,\frac{R^{\gamma_\alpha}}{\gamma_\alpha},
\end{equation*}
because $\int_0^{R}v^{1-1/\alpha}\dd v=R^{\gamma_\alpha}/\gamma_\alpha$. Substituting into
\eqref{eq:spectral}, we get
\begin{equation*}
\Psi_t(\xi)\asymp\frac{\sigma^{2}}{\alpha\gamma_\alpha\Gamma(\alpha)^{2}}\,t^{2\alpha-1},
\qquad\text{while}\qquad
|\xi|^{-\theta\gamma_\alpha}=R^{-\gamma_\alpha}t^{2\alpha-1}\ge r_1^{-\gamma_\alpha}t^{2\alpha-1}.
\end{equation*}
In both regimes, the constants depend only on $\alpha$ and $\sigma$. This
proves~\eqref{eq:Psi-two-sided}.

It remains to prove (iii). By~\eqref{eq:Psi-two-sided}, $\Psi_t$ is bounded. Hence
$\Psi_t\in L^{1}(\R^{N})$ if and only if $\int_{|\xi|\ge1}|\xi|^{-\theta\gamma_\alpha}\dd\xi<\infty$,
that is, $N<\theta\gamma_\alpha$. Assume now that $N<\theta\gamma_\alpha$. By Tonelli's theorem
and~\eqref{eq:EZ2-Fourier}, we have
$\E[|\bz_2(t,x)|^{2}]=(2\pi)^{-N}\int_{\R^{N}}\Psi_t(\xi)\dd\xi<\infty$, so
$\bz_2(t,x)\in L^{2}(\Omega)$ for every $x$. Being a Wiener--It\^o integral of a deterministic
kernel, $\bz_2(t,x)$ is centered Gaussian. By~\eqref{eq:master-implies}, we have $N<4\theta$, so
$G_{\alpha,\theta}(s,\cdot)\in L^{2}(\R^{N})$ and~\eqref{eq:Z2-kernel} holds with a genuine
kernel. The It\^o isometry in its bilinear form then gives
\begin{equation*}
\E\bigl[\bz_2(t,x)\bz_2(t,x')\bigr]
=\sigma^{2}\int_0^{t}\!\!\int_{\R^{N}}G_{\alpha,\theta}(s,x-y)\,G_{\alpha,\theta}(s,x'-y)
\dd y\dd s .
\end{equation*}
This expression depends on $(x,x')$ only through $x-x'$, and Parseval's identity turns it
into~\eqref{eq:covariance}. Conversely, if $N\ge\theta\gamma_\alpha$, then
$\E[|\bz_2(t,x)|^{2}]=+\infty$ by Theorem~\ref{Thm2}, and no such covariance exists.
\end{proof}

\begin{remark}\rm \label{rmk:second-proof}
The proof of (i)--(ii) above does not use Theorem~\ref{Thm2}. In fact, it yields a second,
purely spectral proof of Theorem~\ref{Thm2} in the range $\alpha>\frac12$. Indeed, Tonelli's
theorem applied to~\eqref{eq:EZ2-Fourier} gives, in $[0,\infty]$,
$\E[|\bz_2(t,x)|^{2}]=(2\pi)^{-N}\int_{\R^{N}}\Psi_t(\xi)\dd\xi$, and
by~\eqref{eq:Psi-two-sided} the right-hand side is finite precisely when
$N<\theta\gamma_\alpha$. The restriction $\alpha>\frac12$ costs nothing, since \eqref{eq:master}
forces $\gamma_\alpha>N/\theta>0$. The advantage of this route is that it exhibits the criterion
as a genuine Dalang condition; cf.\ Remark~\ref{rmk:effective}. It is also this route that
extends to the general noises of Section~\ref{S5}.
\end{remark}

\section{Examples, special cases and the phase diagram}
\label{S4}

In this section, we apply Theorem~\ref{Thm2} to several regimes of particular analytical and physical interest. Our aim is to illustrate the unifying nature of the master
inequality~\eqref{eq:master}, and to recover the classical thresholds of the literature.

\subsection{The classical stochastic heat equation: \texorpdfstring{$\alpha=1$, $\theta=2$}{alpha=1, theta=2}}
Consider the standard heat operator perturbed by space--time white noise,
$\partial_t\bz-\Delta\bz=\sigma\,\bw(t,x)$. In this case, Theorem~\ref{Thm2} reduces to
$N<\theta=2$, that is, $N=1$. This is Walsh's classical theorem~\cite{Walsh1986}: the stochastic
heat equation driven by space--time white noise admits a random-field solution only in spatial
dimension one. Here $\kappa=\tfrac12$, so \eqref{eq:variance} gives
$\E|\bz_2(t,x)|^{2}=2C_{1,2,1}\sqrt t$. This provides a useful check on the normalizations. Since
$E_{1,1}(-r)=e^{-r}$, formula~\eqref{eq:Cexplicit} reads
\begin{equation*}
C_{1,2,1}=\frac{\sigma^{2}}{2^{0}\pi^{1/2}\cdot2\cdot\Gamma(\tfrac12)}
\int_0^{\infty}u^{-1/2}e^{-2u}\dd u
=\frac{\sigma^{2}}{2\pi}\cdot\sqrt{\frac{\pi}{2}}
=\frac{\sigma^{2}}{2\sqrt{2\pi}},
\end{equation*}
and we deduce that $\E\bigl[|\bz_2(t,x)|^{2}\bigr]=\sigma^{2}\sqrt{t/(2\pi)}$. This is exactly
$\sigma^{2}\int_0^{t}\!\int_{\R}p_s(y)^{2}\dd y\dd s$, computed from the Gaussian heat kernel
$p_s(y)=(4\pi s)^{-1/2}e^{-y^{2}/4s}$.

\subsection{The space-fractional case: \texorpdfstring{$\alpha=1$, general $\theta>0$}{alpha=1, general theta>0}}
For $\alpha=1$, equation~\eqref{Main-eq} becomes
$\partial_t\bz+(-\Delta)^{\theta/2}\bz=\sigma\,\bw(t,x)$, and~\eqref{eq:master} is the classical
\emph{Dalang condition}~\cite{Dalang1999}, namely $N<\theta$. Concretely:
\begin{itemize}[leftmargin=1.6em,itemsep=2pt]
\item for $\theta\in(0,1]$ (rough fractional diffusion, including the Cauchy case
$\theta=1$), no dimension $N\ge1$ is admissible, and mildness always fails;
\item for $\theta\in(1,2]$, mildness holds exactly in $N=1$;
\item for $\theta\in(2,3]$, mildness holds exactly for $N\in\{1,2\}$;
\item in general, if $n<\theta\le n+1$ for an integer $n\ge0$, mildness holds exactly for
$N\in\{1,\dots,n\}$, in agreement with Corollary~\ref{cor:Nmax}.
\end{itemize}
The Dalang condition was originally derived for SPDEs driven by spatially homogeneous Gaussian
noise. For the symbol $|\xi|^{\theta}$ of the fractional Laplacian, it reduces to the
integrability of $|\xi|^{-\theta}$ at infinity, that is, to $N<\theta$.

\subsection{The time-fractional case: \texorpdfstring{$\theta=2$, $\alpha\in(0,2)$}{theta=2, alpha in (0,2)}}
\label{ss:theta2}
For $\theta=2$, the master condition reads $N<2\bigl(2-\frac1\alpha\bigr)=4-\frac{2}{\alpha}$.
By Theorem~\ref{Thm2} and Corollary~\ref{cor:Nmax}, this gives the following classification. For
$0<\alpha\le\frac12$, we have $4-\frac2\alpha\le0$, and for $\frac12<\alpha\le\frac23$, we have
$4-\frac2\alpha\in(0,1]$; in both cases $N_{\max}=0$, and no dimension is admissible. For
$\frac23<\alpha\le1$, we have $4-\frac2\alpha\in(1,2]$, so that $N_{\max}=1$ and only $N=1$ is
admissible. For $1<\alpha<2$, we have $4-\frac2\alpha\in(2,3)$, so that $N_{\max}=2$ and the
admissible dimensions are exactly $N\in\{1,2\}$.

For $\alpha<1$, the threshold $\alpha>\tfrac23$ in $N=1$ is the one found in
\cite[Section~5.2]{CKK2015}, and it also follows from the Dalang condition of~\cite{CHN2019}; it
was recovered in~\cite{Beltagy}. As explained in Subsection~\ref{rmk:comparison}(4), it is
incompatible with the non-existence assertions of~\cite{Hach,Hach1} in that range.

\subsection{The joint time--space fractional regime}
For genuinely time--space fractional parameters, the admissible region in the
$(\alpha,N/\theta)$-plane is
\begin{equation*}
\mathcal R:=\Bigl\{(\alpha,N/\theta)\in(0,2)\times(0,\infty):
\ \frac N\theta<2-\frac1\alpha\Bigr\}.
\end{equation*}
The function $\alpha\mapsto2-\frac1\alpha$ increases strictly from $-\infty$ as
$\alpha\to0^{+}$. It vanishes at $\alpha=\tfrac12$, takes the value $1$ at $\alpha=1$, and tends
to $\tfrac32$ as $\alpha\to2^{-}$. We deduce the following facts.
\begin{itemize}[leftmargin=1.6em,itemsep=2pt]
\item The curve $N/\theta=2-1/\alpha$ separates the plane into a mild region (below) and a
non-mild region (above).
\item For the classical Laplacian $\theta=2$, increasing $\alpha$ enlarges the set of admissible
dimensions. This set is empty for $\alpha\le\tfrac23$, it equals $\{1\}$ for
$\alpha\in(\tfrac23,1]$, and it equals $\{1,2\}$ for $\alpha\in(1,2)$.
\item For a fixed time order $\alpha>\tfrac12$, increasing the spatial order $\theta$ likewise
enlarges the admissible set, since the admissible dimensions are those with
$N<\theta\gamma_\alpha$.
\item The ratio $N/\theta$ always stays strictly below $\tfrac32$, whatever $\alpha\in(0,2)$. The
value $\tfrac32$ is a supremum that is approached but never attained. In other words, memory
alone cannot buy more than half an extra order of spatial smoothing.
\end{itemize}
This trade-off reflects two competing mechanisms. A smaller $\alpha$ strengthens the time
singularity of the Mittag-Leffler kernel $s^{\alpha-1}E_{\alpha,\alpha}(-s^{\alpha}|\xi|^{\theta})$
at $s=0$, while a larger $\theta$ improves its decay in $\xi$. Remark~\ref{rmk:effective}
quantifies the balance: the two effects combine into the single effective order
$\theta_{\mathrm{eff}}=\theta(2-\frac1\alpha)$.

\subsection{Phase diagram and the critical curve}
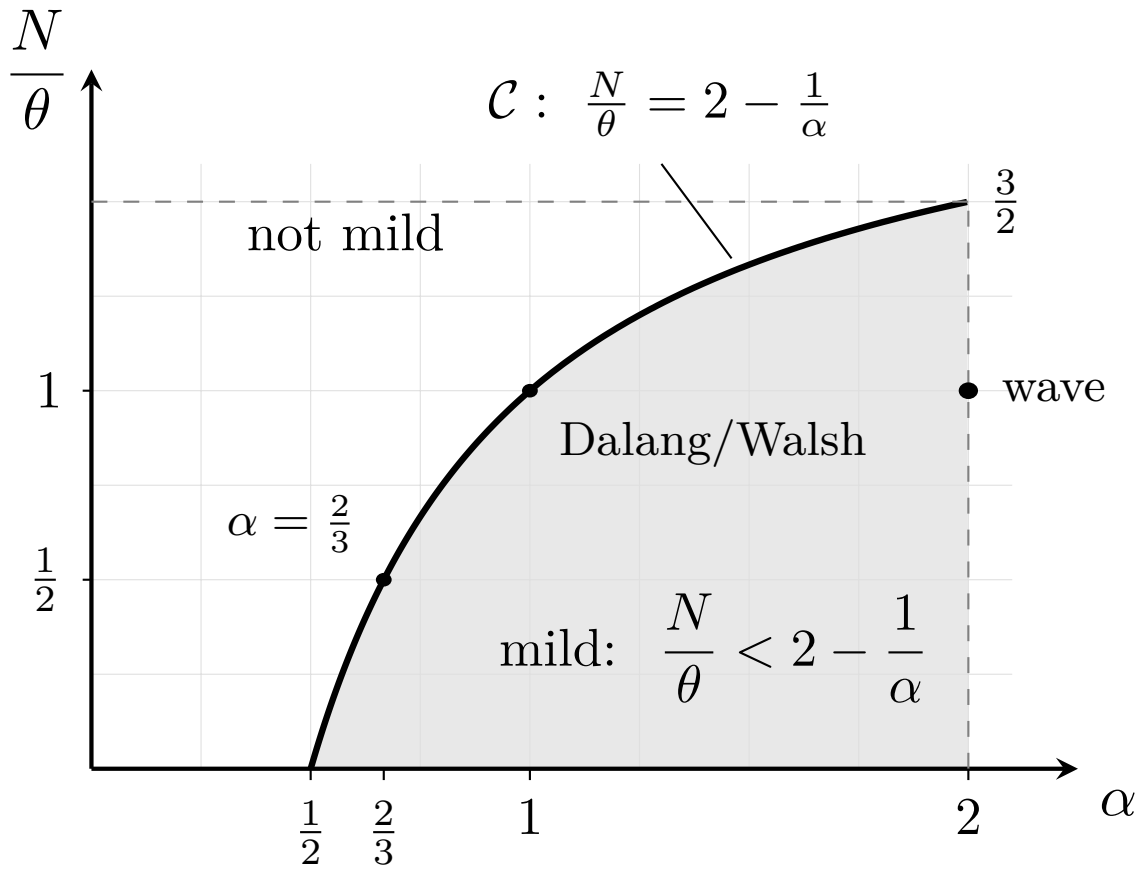
\begin{figure}[H]
\centering
\begin{tikzpicture}[xscale=2.9,yscale=2.5,>=stealth,line join=round]
\fill[gray!18]
  plot[domain=0.5:2,samples=200,smooth] (\x,{2-1/\x}) -- (2,0) -- (0.5,0) -- cycle;
\draw[gray!25,very thin] (0,0) grid[xstep=0.25,ystep=0.25] (2.1,1.6);
\draw[->,thick] (0,0) -- (2.25,0) node[below right] {$\alpha$};
\draw[->,thick] (0,0) -- (0,1.85) node[left] {$\dfrac N\theta$};
\draw[very thick,black]
  plot[domain=0.5:2,samples=200,smooth] (\x,{2-1/\x});
\draw[dashed,gray] (2,0) -- (2,1.5);
\draw[dashed,gray] (0,1.5) -- (2,1.5) node[right,black,font=\small] {$\tfrac32$};
\fill[black] (2,1) circle (0.022);
\node[font=\footnotesize,anchor=west] at (2.03,1.0) {wave};
\foreach \x/\l in {0.5/{\tfrac12},0.6667/{\tfrac23},1/{1},2/{2}}
  \draw (\x,0) -- (\x,-0.03) node[below,font=\small] {$\l$};
\foreach \y/\l in {0.5/{\tfrac12},1/{1}}
  \draw (0,\y) -- (-0.02,\y) node[left,font=\small] {$\l$};
\node[font=\small] at (1.42,0.32) {mild: $\ \dfrac N\theta<2-\dfrac1\alpha$};
\node[font=\small] at (0.58,1.42) {not mild};
\draw[black,thin] (1.30,1.60) -- (1.46,1.35);
\node[font=\small,anchor=south] at (1.30,1.62)
  {$\mathcal C:\ \tfrac N\theta=2-\tfrac1\alpha$};
\fill (1,1) circle (0.018);
\node[font=\footnotesize,anchor=north west] at (1.02,0.98) {Dalang/Walsh};
\fill (0.6667,0.5) circle (0.018);
\node[font=\footnotesize,anchor=south east] at (0.65,0.52) {$\alpha=\tfrac23$};
\end{tikzpicture}
\caption{The phase diagram in the $(\alpha,N/\theta)$-plane for space--time white noise. The
shaded region is the mild region $\mathcal R$, and the critical curve $\mathcal C$ itself belongs
to the non-mild region. The horizontal asymptote $N/\theta=\tfrac32$ as $\alpha\to2^{-}$ is the
ceiling of the range $\alpha<2$. At the wave endpoint $\alpha=2$, the threshold drops to
$N/\theta<1$ (black dot; see Remark~\ref{rmk:wave-endpoint}). The marked point $(1,1)$
corresponds to the classical Dalang condition $N<\theta$, and the point $(\tfrac23,\tfrac12)$ is
the threshold $\alpha=\tfrac23$ relevant for $\theta=2$ and $N=1$.}
\label{fig:phase}
\end{figure}

The curve
\begin{equation*}
\mathcal C:\quad \frac N\theta=2-\frac1\alpha,\qquad\alpha\in(\tfrac12,2),
\end{equation*}
is the exact mildness boundary in the $(\alpha,N/\theta)$-plane; see Figure~\ref{fig:phase}. On
$\mathcal C$, the time exponent $2\alpha-2-\alpha N/\theta$ in~\eqref{eq:factor} equals $-1$, and
we get a logarithmic divergence $\int_0^{t}s^{-1}\dd s=+\infty$. Therefore mildness fails
\emph{on} the critical curve, in accordance with the strict inequality in~\eqref{eq:master}.
Equivalently, $\kappa=0$ in~\eqref{eq:variance}, and the prefactor $t^{\kappa}/\kappa$ blows up.

\subsection{A worked example}
Take $\theta=2$ (classical Laplacian) and $\alpha=\tfrac34$. Then $2-\tfrac1\alpha=2-\tfrac43
=\tfrac23$, so the master condition gives $N<\theta(2-\tfrac1\alpha)=\tfrac43$, hence $N=1$.
The stochastic part is
\begin{equation*}
\bz_2(t,x)=\frac{\sigma}{2\pi}\int_0^{t}\!\!\int_{\R}(t-r)^{-1/4}
\Bigl(\int_{\R}e^{i(x-z)y}E_{3/4,3/4}\bigl(-(t-r)^{3/4}|y|^{2}\bigr)\dd y\Bigr)\bb(\dd r,\dd z).
\end{equation*}
By~\eqref{eq:variance}, its variance is finite, with
$2\alpha-2-\frac{\alpha N}{\theta}=\frac32-2-\frac38=-\frac78>-1$ and
$\kappa=2\alpha-1-\frac{\alpha N}{\theta}=\frac12-\frac38=\frac18$. We obtain
$\E\bigl[|\bz_2(t,x)|^{2}\bigr]=8\,C_{3/4,2,1}\,t^{1/8}$, where $C_{3/4,2,1}<\infty$ by
Lemma~\ref{lem:spatial} (here $N=1<8=4\theta$). The exponent $\kappa=\tfrac18$ is small, because
the parameters sit close to the critical curve: $N=1$, while $\theta\gamma_\alpha=\tfrac43$.

By contrast, for $\alpha=\tfrac35$ and $\theta=2$ we find $\theta\gamma_\alpha
=2(2-\tfrac53)=\tfrac23<1$, so no dimension is admissible. For $\alpha=\tfrac32$ and $\theta=2$,
we find $\theta\gamma_\alpha=\tfrac83$, hence $N\in\{1,2\}$. In that case
$\kappa=2-\tfrac34 N$, that is, $\kappa=\tfrac54$ for $N=1$ and $\kappa=\tfrac12$ for $N=2$.

\subsection{Higher-order fractional Laplacians: \texorpdfstring{$\theta>2$}{theta>2}}
For $\theta>2$, the operator $(-\Delta)^{\theta/2}$ is no longer a singular integral of the
form~\eqref{eq:fracLap-singular}. For instance, $\theta=4$ gives the bi-Laplacian $\Delta^{2}$,
whose kernel changes sign. Our proofs use only the Fourier symbol, so Theorem~\ref{Thm2} applies
verbatim, in agreement with~\cite{CGS2024}, where all spatial orders are allowed. Since the
multiplier $|\xi|^{\theta}$ now grows faster, the admissible dimension grows accordingly. At
$\alpha=1$ and $\theta=4$, we get $N\in\{1,2,3\}$, which is the Dalang condition $N<\theta$. At
$\alpha=\tfrac32$ and $\theta=4$, we get $\theta\gamma_\alpha=\tfrac{16}{3}$, hence
$N\in\{1,\dots,5\}$.

\subsection{The wave endpoint \texorpdfstring{$\alpha=2$}{alpha=2}}

\begin{remark}\rm \label{rmk:wave-endpoint}
At $\alpha=2$, Remark~\ref{rmk:ML-special} gives
$\widehat G_{2,\theta}(s,\xi)=sE_{2,2}(-s^{2}|\xi|^{\theta})=\sin(s|\xi|^{\theta/2})/|\xi|^{\theta/2}$.
An elementary computation then yields
\begin{equation*}
\int_0^{t}\bigl|\widehat G_{2,\theta}(s,\xi)\bigr|^{2}\dd s
=\frac{t}{2|\xi|^{\theta}}-\frac{\sin(2t|\xi|^{\theta/2})}{4|\xi|^{3\theta/2}}
\ \asymp_t\ \min\bigl\{1,|\xi|^{-\theta}\bigr\}.
\end{equation*}
Hence, with the second initial condition $\partial_t\bz(0,\cdot)=0$, the stochastic wave
equation $\partial_t^{2}\bz+(-\Delta)^{\theta/2}\bz=\sigma\bw$ has a random-field solution if and
only if $N<\theta$. This agrees with the Dalang condition of \cite[(1.14) and Lemma~3.2]{CGS2024},
which is stated separately at $\beta=2$ and reads $d<\alpha$ for $\gamma=0$; for $\theta=2$ it is
the classical restriction $N=1$. Since $\theta\gamma_\alpha\to\frac32\theta$ as $\alpha\to2^{-}$, we
conclude that the admissible region is \emph{discontinuous} at the wave endpoint. For $\theta=2$,
for instance, $N=2$ is admissible for every $\alpha\in(1,2)$, but not for $\alpha=2$. The
mechanism can be read off Theorem~\ref{Thm3}. For $\alpha<2$, the high-frequency part of $\Psi_t$
saturates at the $t$-independent level
$\frac{\sigma^{2}}{\alpha}\Lambda_\alpha(\infty)|\xi|^{-\theta\gamma_\alpha}$, whereas at
$\alpha=2$ it grows linearly in $t$. Accordingly, $\Lambda_\alpha(\infty)\to\infty$ as
$\alpha\to2^{-}$ by~\eqref{eq:Lambda-closed}. A similar discontinuity of H\"older exponents as
$\alpha\to2^{-}$ was observed in \cite{ChenHu2022} and \cite{GSS2024}. For the wave equation
driven by fractional noise, necessary and sufficient conditions are given in~\cite{BalanTudor2010}
and~\cite{LHW}.
\end{remark}

\section{Gaussian noise that is white or fractional in time and colored in space}
\label{S5}

\subsection{The second moment of the stochastic convolution}
\label{ss:H-extension}

Throughout this section, $H\in(0,1)$ and $\mu\neq0$ is a symmetric tempered measure on $\R^{N}$.
The noise $W^{H,\mu}$, the space $\Hs_{H,\mu}$, the stochastic convolution~\eqref{eq:Z2-general},
the function $g$ and the spectral function $\Phi_t$ of~\eqref{eq:Phi-def} are as in
Subsections~\ref{ss:main} and~\ref{ss:noise-prelim}. We first identify the second moment.

\begin{lemma}\label{lem:second-moment}
Let $t>0$ and $x\in\R^{N}$. Then $\bz_2^{H,\mu}(t,x)\in L^{2}(\Omega)$ if and only if
$\int_{\R^{N}}\Phi_t\dd\mu<\infty$, and in that case
\begin{equation}\label{eq:EZ2-general}
\E\bigl[|\bz_2^{H,\mu}(t,x)|^{2}\bigr]=\sigma^{2}\int_{\R^{N}}\Phi_t(\xi)\,\mu(\dd\xi).
\end{equation}
\end{lemma}

\begin{proof}
The partial Fourier transform in $z$ of the tempered distribution $K_{t,x}$
of~\eqref{eq:Z2-general} is the function $e^{-i\xi\cdot x}g(t-r,\xi)\mathbf 1_{(0,t)}(r)$. Since
$|g(s,\xi)|\le Cs^{\alpha-1}$ by Lemma~\ref{lem:ML-bounds}(i), this function is integrable in $r$,
uniformly in $\xi$. Hence the space--time Fourier transform of $K_{t,x}$ is the bounded continuous
function
\begin{equation*}
\widetilde K_{t,x}(\tau,\xi)=e^{-i(\tau t+\xi\cdot x)}\int_0^{t}e^{i\tau s}g(s,\xi)\dd s,
\qquad\text{so that}\qquad
|\widetilde K_{t,x}(\tau,\xi)|=\bigl|\Fou_s[\mathbf 1_{(0,t)}g(\cdot,\xi)](-\tau)\bigr| .
\end{equation*}
By the isometry described in Subsection~\ref{ss:noise-prelim}, $K_{t,x}\in\Hs_{H,\mu}$ if and only
if $\widetilde K_{t,x}\in L^{2}(\nu_{H,\mu})$, and then
$\E|W(K_{t,x})|^{2}=\|\widetilde K_{t,x}\|_{L^{2}(\nu_{H,\mu})}^{2}$. Since $w_H$ is even, Tonelli's
theorem gives $\|\widetilde K_{t,x}\|_{L^{2}(\nu_{H,\mu})}^{2}=\int_{\R^{N}}\Phi_t\dd\mu$ in
$[0,\infty]$, and the claim follows.
\end{proof}

In the white-noise case of Example~\ref{ex:noises}(a), Plancherel's identity in time gives
$\Phi_t(\xi)=\int_0^{t}g(s,\xi)^{2}\dd s$. Hence~\eqref{eq:EZ2-general}
reproduces~\eqref{eq:EZ2-Fourier}, and $\sigma^{2}\Phi_t=\Psi_t$ is the spectral density of
Theorem~\ref{Thm3}.
\subsection{The temporal profile}

All the analysis is concentrated in one function of one variable. Throughout, we write
$f_\alpha(u):=u^{\alpha-1}E_{\alpha,\alpha}(-u^{\alpha})$ for $u>0$, as in the proof of
Theorem~\ref{Thm3}. By Lemma~\ref{lem:ML-bounds}(ii), \eqref{eq:ML-derivative} and, when
$\alpha=1$, Lemma~\ref{lem:ML-bounds}(iv), we have
\begin{equation}\label{eq:f-bounds}
\begin{gathered}
|f_\alpha(u)|\le C\,u^{\alpha-1}(1+u)^{-2\alpha},\\
|f_\alpha'(u)|=u^{\alpha-2}\bigl|E_{\alpha,\alpha-1}(-u^{\alpha})\bigr|\le C\,u^{\alpha-2}(1+u)^{-2\alpha},
\end{gathered}
\qquad u>0 .
\end{equation}
In particular, $f_\alpha\in L^{1}(0,\infty)$. As in the proof of Theorem~\ref{Thm3}, we also have
\begin{equation}\label{eq:f-hat}
\widehat{f_\alpha}(\tau)=\frac{1}{1+(i\tau)^{\alpha}},\qquad
\bigl|1+(i\tau)^{\alpha}\bigr|^{2}=1+2|\tau|^{\alpha}\cos\tfrac{\pi\alpha}{2}+|\tau|^{2\alpha},
\qquad \tau\in\R .
\end{equation}

\begin{definition}\label{def:temporal}
For $\alpha\in(0,2)$, $H\in(0,1)$ and $T\in(0,\infty]$, we set
\begin{equation*}
\Tp_{\alpha,H}(T):=\int_{\R}w_H(\tau)\,\bigl|\Fou\bigl[f_\alpha\mathbf 1_{(0,T)}\bigr](\tau)\bigr|^{2}
\dd\tau\ \in[0,\infty].
\end{equation*}
For $H=\frac12$, Plancherel's identity and~\eqref{eq:Lambda-f} give
$\Tp_{\alpha,1/2}(T)=\int_0^{T}f_\alpha^{2}=\alpha^{-1}\Lambda_\alpha(T^{\alpha})$.
\end{definition}

\begin{lemma}\label{lem:temporal}
Let $\alpha\in(0,2)$ and $H\in(0,1)$.
\begin{enumerate}[leftmargin=2.4em,itemsep=3pt]
\item[(i)] If $\alpha\le1-H$, then $\Tp_{\alpha,H}(T)=+\infty$ for every $T\in(0,\infty]$.
\item[(ii)] If $\alpha>1-H$, then $\Tp_{\alpha,H}$ is finite and continuous on $(0,\infty]$.
Moreover, there are constants $0<c\le C<\infty$, depending only on $\alpha$ and $H$, such that
\begin{equation}\label{eq:T-two-sided}
c\,\min\bigl\{T^{2\alpha+2H-2},1\bigr\}\le\Tp_{\alpha,H}(T)\le C\,\min\bigl\{T^{2\alpha+2H-2},1\bigr\},
\qquad T\in(0,\infty].
\end{equation}
\item[(iii)] If $\alpha>1-H$, then
\begin{equation}\label{eq:T-infty}
\Tp_{\alpha,H}(\infty)
=\frac{\Gamma(2H+1)\,\sin(\pi H)\,\sin\bigl(\frac{\pi(\alpha+2H-2)}{2}\bigr)}
{\alpha\,\sin\bigl(\frac{2\pi(1-H)}{\alpha}\bigr)\,\sin\bigl(\frac{\pi\alpha}{2}\bigr)},
\end{equation}
understood by continuity at the removable singularity $\alpha=2-2H$. For $H=\frac12$, this is
$\alpha^{-1}\Lambda_\alpha(\infty)$, with $\Lambda_\alpha(\infty)$ as in~\eqref{eq:Lambda-closed}.
\end{enumerate}
Moreover, for every $T\in(0,\infty)$,
\begin{equation}\label{eq:T-scaling}
\Tp_{\alpha,H}(T)=T^{2\alpha+2H-2}L_{\alpha,H}(T),
\qquad
L_{\alpha,H}(T):=\int_{\R}w_H(\zeta)\,\bigl|\widehat{k_T}(\zeta)\bigr|^{2}\dd\zeta,
\end{equation}
where $k_T(v):=v^{\alpha-1}E_{\alpha,\alpha}(-T^{\alpha}v^{\alpha})\mathbf 1_{(0,1)}(v)$. The same
formula defines $L_{\alpha,H}(0)$, with $k_0(v)=\Gamma(\alpha)^{-1}v^{\alpha-1}\mathbf 1_{(0,1)}(v)$,
and $L_{\alpha,H}(0)\in(0,\infty)$ if and only if $\alpha>1-H$. If $\alpha>1-H$, the constants
in~\eqref{eq:T-two-sided} can be chosen so that $c\le L_{\alpha,H}(T)\le C$ for $T\in[0,1]$.
\end{lemma}

\begin{proof}
The substitution $u=Tv$ gives $\Fou[f_\alpha\mathbf 1_{(0,T)}](\tau)=T^{\alpha}\widehat{k_T}(T\tau)$.
The further substitution $\zeta=T\tau$ in the definition of $\Tp_{\alpha,H}$ produces the
factor $T^{2\alpha}\cdot T^{-1}\cdot T^{-(1-2H)}=T^{2\alpha+2H-2}$, and we obtain
\eqref{eq:T-scaling}.

We first assume that $\alpha>1-H$. For $T\ge0$, consider the function
$\varphi_T(v)=v^{\alpha-1}E_{\alpha,\alpha}(-T^{\alpha}v^{\alpha})$. By
\eqref{eq:ML-derivative} with $\lambda=-T^{\alpha}$ and Lemma~\ref{lem:ML-bounds}(i), it
satisfies the hypotheses of Lemma~\ref{lem:fourier-decay} on $(0,1]$, with $a=\alpha$ and
$A=\sup_{r\ge0}(|E_{\alpha,\alpha}(-r)|+|E_{\alpha,\alpha-1}(-r)|)$, which does not depend on
$T$. Hence, for all $T\ge0$ and $\zeta\in\R$,
\begin{equation*}
|\widehat{k_T}(\zeta)|\le D(\zeta):=C\min\bigl\{1,|\zeta|^{-\min(\alpha,1)}\bigl(1+\log(1+|\zeta|)\bigr)\bigr\}.
\end{equation*}
The function $w_HD^{2}$ is integrable. Near $\zeta=0$ this holds because $1-2H>-1$. At infinity
it holds because $1-2H-2\min(\alpha,1)<-1$, which is equivalent to $\alpha>1-H$ since $1>1-H$.
As $T\to T'$ in $[0,\infty)$, we have $k_T\to k_{T'}$ in $L^{1}(0,1)$ by dominated convergence, so
$\widehat{k_T}\to\widehat{k_{T'}}$ pointwise. Applying dominated convergence once more, we deduce
that $L_{\alpha,H}$ is finite and continuous on $[0,\infty)$. It is also strictly positive.
Indeed, if $L_{\alpha,H}(T)=0$, then $\widehat{k_T}=0$ almost everywhere, hence $k_T=0$, which is
impossible since $k_T(v)\sim\Gamma(\alpha)^{-1}v^{\alpha-1}$ as $v\to0$. By~\eqref{eq:T-scaling},
$\Tp_{\alpha,H}$ is finite, positive and continuous on $(0,\infty)$.

To control large values of $T$, we compare with~\eqref{eq:f-hat}. For $T\ge1$, we write
$\Fou[f_\alpha\mathbf 1_{(0,T)}]=\widehat{f_\alpha}-R_T$, where
$R_T(\tau)=\int_T^{\infty}e^{-i\tau u}f_\alpha(u)\dd u$. By~\eqref{eq:f-bounds}, we have
$|R_T(\tau)|\le\int_T^{\infty}|f_\alpha|\le CT^{-\alpha}$. An integration by parts also gives
$|R_T(\tau)|\le|\tau|^{-1}\bigl(|f_\alpha(T)|+\int_T^{\infty}|f_\alpha'|\bigr)\le C|\tau|^{-1}T^{-\alpha-1}$.
Splitting the $\tau$-integral at $|\tau|=1/T$, we obtain
\begin{equation*}
\int_{\R}w_H|R_T|^{2}\dd\tau
\le C\int_{|\tau|\le1/T}|\tau|^{1-2H}T^{-2\alpha}\dd\tau
+C\int_{|\tau|>1/T}|\tau|^{-1-2H}T^{-2\alpha-2}\dd\tau
\le C\,T^{-2\alpha-2+2H}.
\end{equation*}
On the other hand, \eqref{eq:f-hat} gives
$\Tp_{\alpha,H}(\infty)=\int w_H|\widehat{f_\alpha}|^{2}
=2c_H\int_0^{\infty}\tau^{1-2H}(1+2\tau^{\alpha}\cos\frac{\pi\alpha}{2}+\tau^{2\alpha})^{-1}\dd\tau$.
This quantity is finite and positive, because the denominator is positive for $\alpha<2$ and
$1-2H-2\alpha<-1$. By Minkowski's inequality in $L^{2}(w_H\dd\tau)$, we deduce that
$|\Tp_{\alpha,H}(T)^{1/2}-\Tp_{\alpha,H}(\infty)^{1/2}|\le CT^{-\alpha-1+H}\to0$ as
$T\to\infty$. Hence $\Tp_{\alpha,H}$ is continuous at $\infty$.

We now put $a:=2\alpha+2H-2>0$ and $Q(T):=\Tp_{\alpha,H}(T)/\min\{T^{a},1\}$ for
$T\in(0,\infty]$. By the two previous paragraphs, $Q$ is positive and continuous on $(0,\infty]$.
Moreover, $Q=L_{\alpha,H}$ on $(0,1]$, so that $Q(T)\to L_{\alpha,H}(0)\in(0,\infty)$ as $T\to0^{+}$.
Hence $Q$ is bounded above and below by positive constants depending only on $\alpha$ and $H$,
which is~\eqref{eq:T-two-sided}. The same constants satisfy $c\le L_{\alpha,H}\le C$ on $[0,1]$,
by continuity of $L_{\alpha,H}$ at $0$. This proves (ii).

For (iii), we substitute $x=\tau^{\alpha}$ in the last expression for $\Tp_{\alpha,H}(\infty)$ and
get
\begin{equation*}
\Tp_{\alpha,H}(\infty)=\frac{2c_H}{\alpha}\int_0^{\infty}
\frac{x^{\nu-1}\dd x}{x^{2}+2x\cos\frac{\pi\alpha}{2}+1},
\qquad \nu:=\frac{2-2H}{\alpha}\in(0,2).
\end{equation*}
We now apply Lemma~\ref{lem:integral} with $\varphi=\frac{\pi\alpha}{2}$. Since
$2\pi c_H=\Gamma(2H+1)\sin(\pi H)$ and $(1-\nu)\frac{\pi\alpha}{2}=\frac{\pi(\alpha+2H-2)}{2}$, we
obtain~\eqref{eq:T-infty}. The only point of $(1-H,2)$ where $\sin(\nu\pi)$ vanishes is $\nu=1$,
that is, $\alpha=2-2H$, and the numerator vanishes there as well.

It remains to prove (i) and the statement about $L_{\alpha,H}(0)$. Let $\alpha\le1-H$, so that
$\alpha<1$ and $1-2H-2\alpha\ge-1$. For $T=\infty$, \eqref{eq:f-hat} gives
$|\widehat{f_\alpha}(\tau)|\sim|\tau|^{-\alpha}$, and therefore $\Tp_{\alpha,H}(\infty)=\infty$.
For $T\in(0,\infty)$, we split
$f_\alpha\mathbf 1_{(0,T)}=\Gamma(\alpha)^{-1}u^{\alpha-1}\mathbf 1_{(0,T)}+\psi\mathbf 1_{(0,T)}$,
where $\psi(u):=u^{\alpha-1}\bigl(E_{\alpha,\alpha}(-u^{\alpha})-\Gamma(\alpha)^{-1}\bigr)$.
By~\eqref{eq:ML-derivative}, we have
$\psi'(u)=u^{\alpha-2}\bigl(E_{\alpha,\alpha-1}(-u^{\alpha})-\Gamma(\alpha-1)^{-1}\bigr)$. Since
$E_{\alpha,\beta}(-r)-\Gamma(\beta)^{-1}=O(r)$ on bounded sets, $\psi$ satisfies the hypotheses of
Lemma~\ref{lem:fourier-decay} with $a=2\alpha$. Thus
$\Fou[\psi\mathbf 1_{(0,T)}](\tau)=O(|\tau|^{-2\alpha}+|\tau|^{-1}\log|\tau|)=o(|\tau|^{-\alpha})$,
because $\alpha<1$. Moreover, the classical formula
$\int_0^{\infty}e^{-i\tau u}u^{\alpha-1}\dd u=\Gamma(\alpha)(i\tau)^{-\alpha}$ (an improper
integral, $0<\alpha<1$) and an integration by parts on $(T,\infty)$ give
\begin{equation*}
\Gamma(\alpha)^{-1}\int_0^{T}e^{-i\tau u}u^{\alpha-1}\dd u=(i\tau)^{-\alpha}+O\bigl(T^{\alpha-1}|\tau|^{-1}\bigr).
\end{equation*}
We infer that $|\Fou[f_\alpha\mathbf 1_{(0,T)}](\tau)|\ge\frac12|\tau|^{-\alpha}$ for $|\tau|$
large. Therefore
\begin{equation*}
\Tp_{\alpha,H}(T)\ge\frac{c_H}{4}\int_{|\tau|\ge\tau_0}|\tau|^{1-2H-2\alpha}\dd\tau=\infty .
\end{equation*}
The same argument, applied to $k_0$, shows that $L_{\alpha,H}(0)=\infty$ when $\alpha\le1-H$. For
$\alpha>1-H$, finiteness and positivity of $L_{\alpha,H}(0)$ were shown above.
\end{proof}

\subsection{Proof of Theorem~\ref{thm:general}}

\begin{proof}[Proof of Theorem~\ref{thm:general}]
By Lemma~\ref{lem:second-moment}, $\bz_2^{H,\mu}(t,x)\in L^{2}(\Omega)$ if and only if
$\int\Phi_t\dd\mu<\infty$, and then~\eqref{eq:EZ2-general} holds. It remains to analyze $\Phi_t$.
Fix $t>0$ and $\xi\neq0$, and put $\rho:=|\xi|^{\theta}$ and $T:=t\rho^{1/\alpha}$. Since
$g(s,\xi)=\rho^{(1-\alpha)/\alpha}f_\alpha(\rho^{1/\alpha}s)$, the substitution $u=\rho^{1/\alpha}s$
gives
\begin{equation*}
\Fou_s\bigl[\mathbf 1_{(0,t)}g(\cdot,\xi)\bigr](\tau)
=\rho^{-1}\,\Fou\bigl[f_\alpha\mathbf 1_{(0,T)}\bigr](\rho^{-1/\alpha}\tau).
\end{equation*}
The substitution $\tau=\rho^{1/\alpha}\zeta$ in~\eqref{eq:Phi-def} then produces the factor
$\rho^{-2}\rho^{(2-2H)/\alpha}=\rho^{-\gamma_{\alpha,H}}$. We obtain
\begin{equation}\label{eq:Phi-scaling}
\Phi_t(\xi)=|\xi|^{-\theta\gamma_{\alpha,H}}\,\Tp_{\alpha,H}\bigl(t|\xi|^{\theta/\alpha}\bigr),
\qquad \xi\neq0.
\end{equation}
For $\xi=0$, we have $g(s,0)=s^{\alpha-1}/\Gamma(\alpha)$, and the substitution $s=tv$ yields
\begin{equation*}
\Phi_t(0)=t^{2\alpha+2H-2}L_{\alpha,H}(0).
\end{equation*}

If $\alpha\le1-H$, Lemma~\ref{lem:temporal}(i) and the last statement of
Lemma~\ref{lem:temporal} show that $\Phi_t\equiv+\infty$. Since $\mu\neq0$, we deduce that
$\int\Phi_t\dd\mu=+\infty$, so $\bz_2^{H,\mu}(t,x)\notin L^{2}(\Omega)$.

If $\alpha>1-H$, then~\eqref{eq:Phi-scaling} and~\eqref{eq:T-two-sided} give, for $\xi\neq0$,
\begin{equation*}
\Phi_t(\xi)\asymp|\xi|^{-\theta\gamma_{\alpha,H}}
\min\bigl\{(t|\xi|^{\theta/\alpha})^{2\alpha+2H-2},1\bigr\}
=\min\bigl\{t^{2\alpha+2H-2},|\xi|^{-\theta\gamma_{\alpha,H}}\bigr\},
\end{equation*}
because $\alpha\gamma_{\alpha,H}=2\alpha+2H-2$. At $\xi=0$, we have
$\Phi_t(0)=t^{2\alpha+2H-2}L_{\alpha,H}(0)$ with $c\le L_{\alpha,H}(0)\le C$ by
Lemma~\ref{lem:temporal}. Since the right-hand side of~\eqref{eq:Phi-two-sided} equals
$t^{2\alpha+2H-2}$ times $c$ or $C$ at $\xi=0$ (with the convention
$|0|^{-\theta\gamma_{\alpha,H}}=+\infty$), this proves~\eqref{eq:Phi-two-sided}. For fixed $t>0$,
we have $\min\{t^{2\alpha+2H-2},|\xi|^{-\theta\gamma_{\alpha,H}}\}\asymp_t(1+|\xi|^{\theta\gamma_{\alpha,H}})^{-1}$.
Therefore~\eqref{eq:EZ2-general} is finite if and only if the integral
in~\eqref{eq:general-Dalang} is finite. This condition does not depend on $(t,x)$, which proves
the main assertion.

Suppose finally that $\mu$ is homogeneous of order $\kappa_\mu>0$. Since
$\mu(\{0\})=\lambda^{\kappa_\mu}\mu(\{0\})$ for every $\lambda>0$ and $\mu(\{0\})<\infty$, we have
$\mu(\{0\})=0$. The homogeneity can be written as $\int F\dd\mu=\lambda^{\kappa_\mu}\int F(\lambda\eta)\,\mu(\dd\eta)$
for every nonnegative Borel function $F$ and every $\lambda>0$. We apply this identity with
$\lambda=t^{-\alpha/\theta}$ and $F=\Phi_t$, and we use~\eqref{eq:Phi-scaling}. We obtain
\begin{equation}\label{eq:K-const}
\E\bigl[|\bz_2^{H,\mu}(t,x)|^{2}\bigr]=K_{\alpha,\theta,H,\mu}\,t^{\kappa_{H,\mu}},
\qquad
K_{\alpha,\theta,H,\mu}:=\sigma^{2}\int_{\R^{N}}|\eta|^{-\theta\gamma_{\alpha,H}}\,
\Tp_{\alpha,H}\bigl(|\eta|^{\theta/\alpha}\bigr)\,\mu(\dd\eta),
\end{equation}
with $\kappa_{H,\mu}=2\alpha+2H-2-\alpha\kappa_\mu/\theta$, which is~\eqref{eq:variance-general}.
By~\eqref{eq:T-two-sided}, we have
\begin{equation*}
K_{\alpha,\theta,H,\mu}\asymp\int_{\R^{N}}\min\bigl\{1,|\eta|^{-\theta\gamma_{\alpha,H}}\bigr\}
\,\mu(\dd\eta).
\end{equation*}
The ball $\{|\eta|\le1\}$ has finite $\mu$-measure, and the dyadic shells
$\{2^{k}<|\eta|\le2^{k+1}\}$, $k\ge0$, have $\mu$-measure $2^{k\kappa_\mu}m_0$, where $m_0>0$
because $\mu\neq0$ and $\mu(\{0\})=0$. It follows that $K_{\alpha,\theta,H,\mu}<\infty$ if and only
if $\sum_{k\ge0}2^{k(\kappa_\mu-\theta\gamma_{\alpha,H})}<\infty$, that is,
$\kappa_\mu<\theta\gamma_{\alpha,H}$. In that case, $\kappa_{H,\mu}>0$.
\end{proof}

\begin{proof}[Proof of Corollary~\ref{conj:H}]
By Example~\ref{ex:noises}(b), the noise is $W^{H,\mu_{\mathbf H}}$. The density of
$\mu_{\mathbf H}$ is locally integrable, since each exponent $1-2H_j$ exceeds $-1$. It is also
symmetric, of polynomial growth, and homogeneous of degree $\sum_j(1-2H_j)$. Hence
$\mu_{\mathbf H}$ is a symmetric tempered measure, homogeneous of order
$\kappa_\mu=N+\sum_j(1-2H_j)=\sum_j(2-2H_j)>0$. Theorem~\ref{thm:general} then gives the claim,
with variance exponent $\kappa_{H,\mu_{\mathbf H}}=2\alpha+2H-2-\frac{\alpha}{\theta}\sum_j(2-2H_j)$.
\end{proof}

\subsection{Consequences and consistency checks}

\begin{remark}\rm \label{rmk:conj-consistency}
Theorem~\ref{thm:general} and Corollary~\ref{conj:H} contain, or are consistent with, the
following results.
\begin{enumerate}[leftmargin=2.4em,itemsep=3pt]
\item[(i)] For $H=H_j=\tfrac12$, the right-hand side of~\eqref{eq:conjecture-H} is
$\theta\bigl(2-\tfrac1\alpha\bigr)$, and Corollary~\ref{conj:H} reduces to Theorem~\ref{Thm2}.
\item[(ii)] Condition~\eqref{eq:general-Dalang} is also \emph{necessary} for the linear
multiplicative equation. Consider $u(t,x)=u_0+\sigma\,\delta\bigl(K_{t,x}\,u\bigr)$, where
$u_0\neq0$ is a constant initial datum (with zero initial velocity if $\alpha>1$) and $\delta$ is
the Skorokhod integral (divergence) associated with $W^{H,\mu}$; see~\cite[Section~1.3]{ND}.
Suppose that $u(r,z)\in L^{2}(\Omega)$ for $0\le r\le t$, that $K_{t,x}u$ belongs to the domain
of $\delta$ (in particular, $K_{t,x}u\in L^{2}(\Omega;\Hs_{H,\mu})$), and that $u$ solves this
equation. Since $\delta$ has zero mean, $\E[u(r,z)]=u_0$. For $v$ in the domain of $\delta$, the
duality $\E[\delta(v)W(h)]=\langle\E[v],h\rangle_{\Hs_{H,\mu}}$ shows that the projection of
$\delta(v)$ onto the first Wiener chaos is $W(\E[v])$, where $\E[v]\in\Hs_{H,\mu}$ is the Bochner
expectation. With $v=K_{t,x}u$, we get $\E[v]=u_0K_{t,x}$, so that $K_{t,x}\in\Hs_{H,\mu}$, and
the first chaos of $u(t,x)$ is $\sigma u_0W(K_{t,x})=u_0\,\bz_2^{H,\mu}(t,x)$. By
orthogonality of the Wiener chaoses, $\E|u(t,x)|^{2}\ge u_0^{2}+u_0^{2}\,\E|\bz_2^{H,\mu}(t,x)|^{2}$,
and Theorem~\ref{thm:general} shows that~\eqref{eq:general-Dalang} must hold.
\item[(iii)] For $\alpha=1$ and $\theta=2$, we have $\theta\gamma_{1,H}=4H$, and
\eqref{eq:general-Dalang} becomes $\int\mu(\dd\xi)(1+|\xi|^{2})^{-2H}<\infty$. For spatially white
noise this is $H>N/4$. For the Riesz covariance $|x|^{-\kappa}$ of Example~\ref{ex:noises}(c), it
is $\kappa<4H$; in the notation of~\cite{BalanTudor2008}, where the Riesz kernel of order
$a\in(0,N)$ is $|x|^{-(N-a)}$, this reads $H>(N-a)/4$. These are the necessary and sufficient
conditions of Balan and Tudor \cite{BalanTudor2008} for $H>\frac12$ (see also the erratum
to~\cite{BalanTudor2008}); for spatially white noise, see also~\cite{MaslowskiNualart}. For the fractional Brownian sheet, \eqref{eq:conjecture-H} becomes
$2H+\sum_jH_j>N$.
\item[(iv)] For $H>\frac12$, we have $\gamma_{\alpha,H}>\gamma_\alpha$. Thus noise that is
smoother in time enlarges the admissible set. For such noise, the white-in-time condition
$\int\mu(\dd\xi)/(1+|\xi|^{\theta\gamma_\alpha})<\infty$ is sufficient but not necessary.
\item[(v)] Since $\sum_j(2-2H_j)\to0$ as $H_j\to1^{-}$, while $\theta\gamma_{\alpha,H}>0$ is
fixed, every dimension becomes admissible for spatially sufficiently smooth noise, as soon as
$\alpha>1-H$. In particular, the dimensional restrictions of \cite[Theorems~5.5 and~7.3]{Hach1},
which do not depend on the Hurst indices, cannot hold; see Subsection~\ref{rmk:comparison}(5).
\item[(vi)] Consider noise that is white or fractional in time ($H\in[\frac12,1)$), rough in
space ($H_1<\frac12$), and $N=1$. The existence condition of Guo, Song and Song~\cite{GSS2024} for
the \emph{multiplicative} equation implies $\theta\gamma_{\alpha,H}>3-4H_1$. This is strictly
stronger than the additive condition $\theta\gamma_{\alpha,H}>2-2H_1$ of~\eqref{eq:conjecture-H},
and \cite{GSS2024} shows that their condition is necessary when $H=\frac12$. Thus, for rough
spatial noise, the additive and multiplicative thresholds differ, whereas for space--time white
noise they coincide, by~\cite{CHN2019,CGS2024} and item~(ii). The gap is produced by the second
Wiener chaos, which is the one used in the necessity proof of~\cite{GSS2024}. For the classical heat
equation ($\alpha=1$, $\theta=2$, $H=\frac12$), the multiplicative condition reduces to
$H_1>\frac14$ (see~\cite{GSS2024}, and~\cite{HHLNT2017} for this equation), while the additive
condition $2>2-2H_1$ holds for every $H_1\in(0,1)$.
\end{enumerate}
\end{remark}

\begin{remark}\rm \label{rmk:memory}
The condition $\alpha>1-H$ in~\eqref{eq:general-Dalang} does not involve the space variables. It
expresses the square integrability, against the temporal noise, of the singularity
$s^{\alpha-1}$ of the resolvent kernel at $s=0$. For white noise in time, it reads
$\alpha>\frac12$, which is item (a) of Theorem~\ref{Thm2}. Noise that is smoother in time lowers
this threshold, and it disappears as $H\to1^{-}$. Noise that is rough in time ($H<\frac12$)
raises it above $\frac12$.
\end{remark}

\subsection{The role of the Hurst indices: thresholds and a phase diagram}
\label{ss:illustrations}

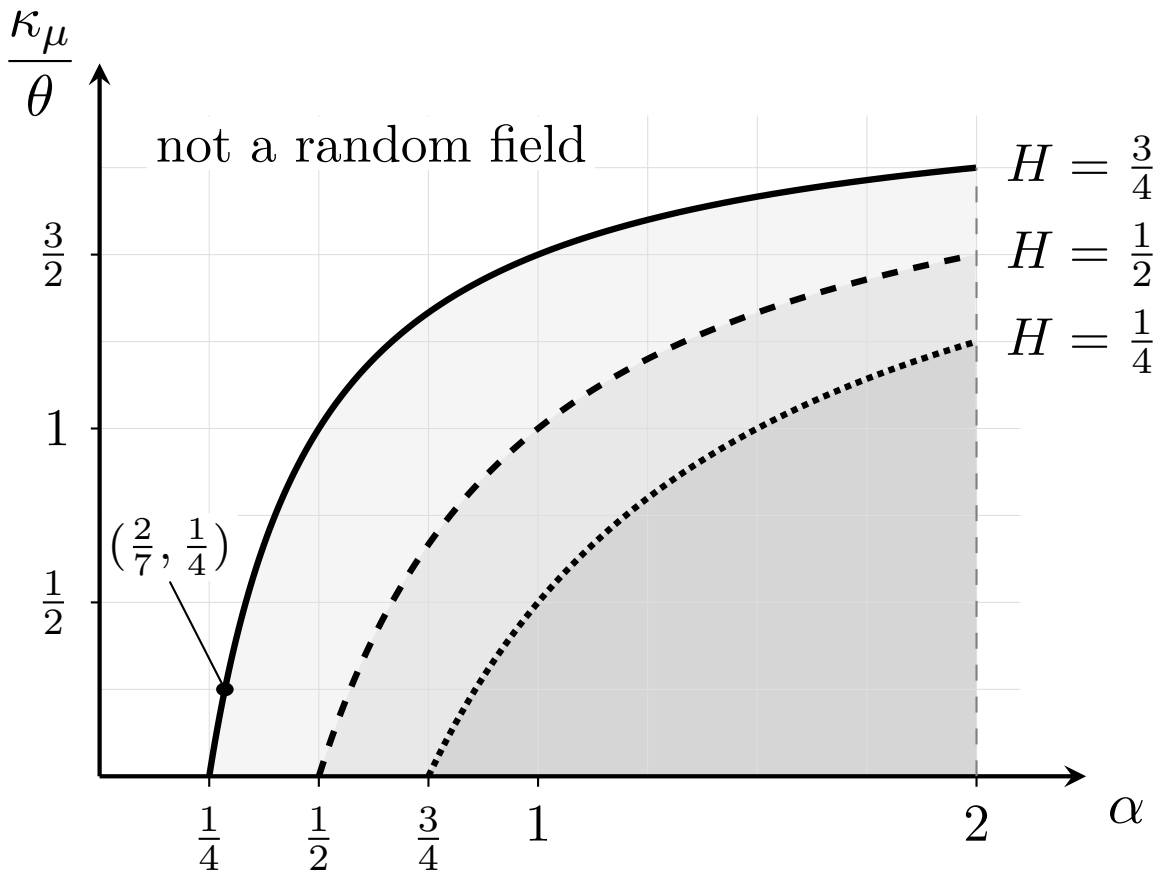
\begin{figure}[H]
\centering
\begin{tikzpicture}[xscale=2.9,yscale=2.3,>=stealth,line join=round]
\fill[gray!8]
  plot[domain=0.25:2,samples=200,smooth] (\x,{2-0.5/\x}) -- (2,0) -- (0.25,0) -- cycle;
\fill[gray!18]
  plot[domain=0.5:2,samples=200,smooth] (\x,{2-1/\x}) -- (2,0) -- (0.5,0) -- cycle;
\fill[gray!32]
  plot[domain=0.75:2,samples=200,smooth] (\x,{2-1.5/\x}) -- (2,0) -- (0.75,0) -- cycle;
\draw[gray!25,very thin] (0,0) grid[xstep=0.25,ystep=0.25] (2.1,1.9);
\draw[->,thick] (0,0) -- (2.25,0) node[below right] {$\alpha$};
\draw[->,thick] (0,0) -- (0,2.05) node[left] {$\dfrac{\kappa_\mu}{\theta}$};
\draw[very thick,black]
  plot[domain=0.25:2,samples=200,smooth] (\x,{2-0.5/\x});
\draw[very thick,black,dashed]
  plot[domain=0.5:2,samples=200,smooth] (\x,{2-1/\x});
\draw[very thick,black,densely dotted]
  plot[domain=0.75:2,samples=200,smooth] (\x,{2-1.5/\x});
\draw[dashed,gray] (2,0) -- (2,1.75);
\node[font=\small,anchor=west] at (2.02,1.75) {$H=\tfrac34$};
\node[font=\small,anchor=west] at (2.02,1.50) {$H=\tfrac12$};
\node[font=\small,anchor=west] at (2.02,1.25) {$H=\tfrac14$};
\foreach \x/\l in {0.25/{\tfrac14},0.5/{\tfrac12},0.75/{\tfrac34},1/{1},2/{2}}
  \draw (\x,0) -- (\x,-0.03) node[below,font=\small] {$\l$};
\foreach \y/\l in {0.5/{\tfrac12},1/{1},1.5/{\tfrac32}}
  \draw (0,\y) -- (-0.02,\y) node[left,font=\small] {$\l$};
\fill (0.2857,0.25) circle (0.02);
\draw[thin] (0.2857,0.25) -- (0.16,0.56);
\node[font=\footnotesize,anchor=south,fill=white,inner sep=1pt] at (0.16,0.56) {$(\tfrac27,\tfrac14)$};
\node[font=\small,fill=white,inner sep=1.5pt] at (0.62,1.82) {not a random field};
\end{tikzpicture}
\caption{Admissible regions for a homogeneous spectral measure of order $\kappa_\mu$ and
temporal Hurst index $H\in\{\frac14,\frac12,\frac34\}$. For each $H$, the stochastic convolution is
a random field exactly below the curve $\mathcal C_H$ (solid: $H=\frac34$; dashed: $H=\frac12$,
which is the curve of Figure~\ref{fig:phase}; dotted: $H=\frac14$). The curve $\mathcal C_H$ starts
at the memory threshold $\alpha=1-H$. The marked point is the example $\theta=2$, $N=1$,
$H=H_1=\frac34$ of Subsection~\ref{ss:main}, whose threshold is $\alpha=\frac27$.}
\label{fig:phase-H}
\end{figure}

Let $\mu$ be homogeneous of order $\kappa_\mu>0$. By Theorem~\ref{thm:general}, the stochastic
convolution is a random field exactly when the point $(\alpha,\kappa_\mu/\theta)$ lies strictly
below the curve
\begin{equation*}
\mathcal C_H:\quad \frac{\kappa_\mu}{\theta}=2-\frac{2-2H}{\alpha},\qquad \alpha\in(1-H,2),
\end{equation*}
which starts at $(1-H,0)$ and increases to the level $1+H$ as $\alpha\to2^{-}$. For space--time
white noise, $H=\frac12$ and $\kappa_\mu=N$, and $\mathcal C_{1/2}$ is the critical curve
$\mathcal C$ of Figure~\ref{fig:phase}. Figure~\ref{fig:phase-H} shows how the admissible region
moves with $H$: noise that is smoother in time shifts the whole curve to the left and upwards.

Consider now the isotropic fractional Brownian sheet with $\theta=2$ and
$H=H_1=\dots=H_N=h\in(0,1)$, so that $\kappa_\mu=N(2-2h)$. The second condition
in~\eqref{eq:conjecture-H} reads $\alpha\bigl(4-2N(1-h)\bigr)>4(1-h)$. We infer that the solution
is a random field if and only if
\begin{equation*}
(N+1)(1-h)<2
\qquad\text{and}\qquad
\alpha>\alpha_{\min}(N,h):=\frac{2(1-h)}{2-N(1-h)} .
\end{equation*}
In particular, the admissible dimensions are exactly the integers $N<\frac{1+h}{1-h}$, and as
$h\to1^{-}$ every dimension becomes admissible. For each admissible $N$, the solution is a random
field if and only if $\alpha\in(\alpha_{\min}(N,h),2)$. We give the thresholds for three
representative values of $h$. For rough noise, $h=\frac14$, only $N=1$ is admissible, with
$\alpha_{\min}(1,\frac14)=\frac65$. For space--time white noise, $h=\frac12$, we find
$\alpha_{\min}(1,\frac12)=\frac23$ and $\alpha_{\min}(2,\frac12)=1$, and no $N\ge3$ is admissible;
this recovers the classification of Subsection~\ref{ss:theta2}. For smooth noise, $h=\frac34$, we
have $\alpha_{\min}(N,\frac34)=\frac{2}{8-N}$, so that the dimensions $N=1,\dots,6$ are admissible,
with thresholds $\frac27$, $\frac13$, $\frac25$, $\frac12$, $\frac23$ and $1$, respectively, and no
$N\ge7$ is admissible.

\section{Regularity, moments and nonlinear extensions}
\label{S6}

\subsection{Sharp spatial modulus}

The two-sided bound~\eqref{eq:Psi-two-sided} gives the exact order of the spatial increments of
$\bz_2$.

\begin{proposition}[Sharp $L^{2}$-modulus in space]\label{prop:spatial-modulus}
Assume~\eqref{eq:master}, set $\beta_\ast:=\theta\gamma_\alpha-N>0$, and fix $t>0$. If
$\beta_\ast<2$, then
\begin{equation*}
\E\bigl[|\bz_2(t,x)-\bz_2(t,x')|^{2}\bigr]\asymp|x-x'|^{\beta_\ast},
\qquad |x-x'|\le1,
\end{equation*}
with constants depending on $\alpha,\theta,N,\sigma$ and $t$. If $\beta_\ast>2$, the left-hand
side is $\asymp|x-x'|^{2}$ for $|x-x'|\le1$, and if $\beta_\ast=2$ it is
$\asymp|x-x'|^{2}\log(1/|x-x'|)$ for $|x-x'|\le\frac12$. Consequently,
$x\mapsto\bz_2(t,x)$ has a version that is H\"older continuous of every order
$<\frac12\min\{\beta_\ast,2\}$, and the exponent $\frac12\min\{\beta_\ast,2\}$ cannot be improved
in $L^{2}(\Omega)$.
\end{proposition}

\begin{proof}
By~\eqref{eq:covariance}, we have
$\E|\bz_2(t,x)-\bz_2(t,x')|^{2}=2(2\pi)^{-N}\int(1-\cos(\xi\cdot(x-x')))\Psi_t(\xi)\dd\xi$. We put
$h:=|x-x'|\le1$ and $e:=(x-x')/h$, and we first assume that $\beta_\ast<2$.
By~\eqref{eq:Psi-two-sided} and $1-\cos u\le\min\{2,u^{2}/2\}$, the integral is bounded by a
constant times
$\int_{|\xi|\le1}h^{2}|\xi|^{2}\dd\xi+\int_{1<|\xi|\le1/h}h^{2}|\xi|^{2-\theta\gamma_\alpha}\dd\xi
+\int_{|\xi|>1/h}|\xi|^{-\theta\gamma_\alpha}\dd\xi$. Since $N+2-\theta\gamma_\alpha>0$ and
$\theta\gamma_\alpha>N$, we get the upper bound $C(h^{2}+h^{\beta_\ast})\le Ch^{\beta_\ast}$.
For the lower bound, consider the set
$S_h:=\{\xi:\ h^{-1}\le|\xi|\le2h^{-1},\ \frac{\pi}{3}\le h\,\xi\cdot e\le\frac{2\pi}{3}\}$, whose
Lebesgue measure is $c_Nh^{-N}$. On $S_h$, we have $1-\cos(\xi\cdot(x-x'))\ge\frac12$ and
$\Psi_t(\xi)\ge ch^{\theta\gamma_\alpha}$, and we obtain the lower bound $ch^{\beta_\ast}$.
Assume next that $\beta_\ast\ge2$. The upper bound follows from $1-\cos u\le u^{2}/2$, which gives
the bound $h^{2}\int_{|\xi|\le1/h}|\xi|^{2}\Psi_t(\xi)\dd\xi+\int_{|\xi|>1/h}\Psi_t(\xi)\dd\xi$.
By~\eqref{eq:Psi-two-sided}, the first integral is bounded when $\beta_\ast>2$ and is
$O(\log(1/h))$ when $\beta_\ast=2$, while the second one is $O(h^{\beta_\ast})=O(h^{2})$. For the
lower bound, we use $1-\cos u\ge u^{2}/4$ for $|u|\le1$. Restricting the integral to
$\{|\xi|\le1/h\}$, we get the lower bound
$\frac{h^{2}}{4}\int_{|\xi|\le1/h}(\xi\cdot e)^{2}\Psi_t(\xi)\dd\xi$. This is $\ge ch^{2}$ in
general, and $\ge ch^{2}\log(1/h)$ when $\beta_\ast=2$, since then
$\int_{1\le|\xi|\le1/h}(\xi\cdot e)^{2}|\xi|^{-\theta\gamma_\alpha}\dd\xi\asymp\log(1/h)$ by
symmetry and polar coordinates.
Since $\bz_2$ is Gaussian, H\"older continuity follows from Kolmogorov's criterion. Finally, the
lower bound shows that no larger exponent is possible for the $L^{2}$-modulus.
\end{proof}

The exponent $\frac12\min\{\theta\gamma_\alpha-N,2\}$ coincides with the spatial exponent
obtained for the nonlinear equation in \cite[Theorem~3.3]{CHN2019} (for $\alpha\le1$ and
$\theta\le2$) and in \cite{ChenHu2022}, and Proposition~\ref{prop:spatial-modulus} shows
that it is optimal in the additive case, for all $\theta>0$. The identity
$\frac{\theta}{2\alpha}\kappa=\frac12(\theta\gamma_\alpha-N)$ shows that the H\"older exponent
degenerates exactly as the critical curve is approached. The same argument, based
on~\eqref{eq:Phi-two-sided} and on the homogeneity of $\mu$ over dyadic shells, applies to a
homogeneous spectral measure of order $\kappa_\mu$ that has an almost everywhere positive density,
such as $\mu_{\mathbf H}$. It gives the exponent
$\frac12\min\{\theta\gamma_{\alpha,H}-\kappa_\mu,2\}$. For the fractional Brownian sheet with
$H\ge\frac12$, this is the exponent $\theta_2$ of Guo, Song, Wang and Xiao~\cite[(3.7)]{GSWX2025},
who proved exact uniform and local moduli of continuity when $\theta_2<1$. Some positivity assumption of this kind is
needed for the lower bound: if $\mu$ is carried by a hyperplane orthogonal to a unit vector $e$,
then the increments in the direction $e$ vanish identically.
Temporal
regularity, exact moduli of continuity and small-ball probabilities are studied in
\cite{CHN2019,ChenHu2022,GSS2024,GSWX2025,CLX2026}.

\subsection{Higher moments}

Once mildness is established, higher moments come for free. Indeed, $\bz_2(t,x)$ is a
Wiener--It\^o integral of a deterministic kernel, hence a centered Gaussian random variable. We
get, for every $p\in[2,\infty)$,
\begin{equation*}
\bigl(\E|\bz_2(t,x)|^{p}\bigr)^{1/p}
=c_{p}\,\bigl(\E|\bz_2(t,x)|^{2}\bigr)^{1/2}
=c_{p}\Bigl(\frac{C_{\alpha,\theta,N}}{\kappa}\Bigr)^{1/2}t^{\kappa/2},
\end{equation*}
where $c_{p}=\bigl(\E|\mathcal N(0,1)|^{p}\bigr)^{1/p}$. In particular, all moments are finite
exactly when the variance is, and no intermittency can occur in this additive-noise setting. The
same holds for the general noises of Section~\ref{S5}, with~\eqref{eq:variance-general} in place
of~\eqref{eq:variance}.

\subsection{Nonlinear extensions}

Consider now a nonlinear forcing $\rho(\bz)\,\bw(t,x)$, where $\rho:\R\to\R$ is Lipschitz and
$\bw$ is space--time white noise. Under condition~\eqref{eq:master}, existence, uniqueness, moment
bounds and intermittency were established in~\cite{CHN2019} for $\theta\le2$. For the
linear multiplicative equation ($\rho(u)=\lambda u$) with constant initial data, sharp moment
asymptotics for all $\theta>0$ were obtained in~\cite{CGS2024}. In both cases, the relevant quantity is precisely the
finiteness of $\int_0^{t}\|G_{\alpha,\theta}(s,\cdot)\|_{L^{2}}^{2}\dd s$, which we established
in~\eqref{eq:factor}. For colored or rough noise, the picture is more subtle, as
Remark~\ref{rmk:conj-consistency}(vi) shows. We refer to
\cite{CHHH2017,GSS2024,MMEM,SV,MijenaNane2015} and  \cite{FoondunNane,HHLNT2017,SSX2020} for
results in this direction.

\section*{Declarations}

\noindent\textbf{Funding.} This research received no external funding.

\noindent\textbf{Conflict of interest.} The authors declare that they have no conflicts of interest.

\noindent\textbf{Data availability.} No datasets were generated or analyzed during the current study.


\end{document}